\documentclass[11pt]{article}
\usepackage[a4paper,margin=29mm]{geometry}
\usepackage[T1]{fontenc}
\usepackage{lmodern}
\usepackage{amsmath,amssymb,amsthm,mathtools}
\usepackage{microtype}
\usepackage{enumitem}
\usepackage{xcolor}
\usepackage{hyperref}
\usepackage{fancyhdr}
\definecolor{linkblue}{HTML}{205493}
\hypersetup{colorlinks=true,linkcolor=linkblue,citecolor=linkblue,urlcolor=linkblue,pdfauthor={Weifeng Sun}}
\setlist{nosep,leftmargin=2em}
\newtheorem{theorem}{Theorem}[section]
\newtheorem{lemma}[theorem]{Lemma}
\newtheorem{proposition}[theorem]{Proposition}
\newtheorem{corollary}[theorem]{Corollary}
\theoremstyle{definition}
\newtheorem{definition}[theorem]{Definition}
\theoremstyle{remark}
\newtheorem{remark}[theorem]{Remark}
\numberwithin{equation}{section}
\newcommand{\Hmix}[2]{H_{\mathrm e,\mathrm b}^{#1,#2}}
\newcommand{\dd}{\,\mathrm d}
\newcommand{\Div}{\operatorname{div}}
\newcommand{\Id}{\operatorname{Id}}

\hypersetup{pdftitle={Deformations of Z/2Z-harmonic 1-forms via the Banach implicit function theorem}}
\title{Deformations of \(\mathbb Z/2\mathbb Z\)-harmonic 1-forms\\
via the Banach implicit function theorem}
\author{Weifeng Sun}
\date{}
\begin{document}
\maketitle
\begin{abstract}
We prove Donaldson's deformation theorem for nondegenerate
\(\mathbb Z/2\mathbb Z\)-harmonic 1-forms with smooth branch set.
The key construction is a smoothing extension of normal vector fields
that avoids the loss of derivatives. Together with weighted elliptic
estimates, it gives a \(\mathcal{C}^1\) map between fixed Banach spaces
whose linearization with respect to the unknowns is invertible, so the
classical implicit function theorem applies.
\end{abstract}

\section{Introduction}\label{sec:introduction}

\subsection{Overview and background}

Let \(M\) be a closed connected smooth manifold of dimension \(n\geq3\).
We study the deformation theory of
\(\mathbb Z/2\mathbb Z\)-harmonic 1-forms with branch set
\(\Sigma\subset M\), a nonempty closed embedded smooth cooriented codimension-two submanifold. Such
1-forms arise in gauge-theoretic limits and branched calibrated
geometry~\cite{Donaldson,HeSpecialLagrangian}. The deformation problem asks
whether a nondegenerate \(\mathbb Z/2\mathbb Z\)-harmonic 1-form persists as the metric and periods
vary, allowing the branch set to move.

Donaldson established local existence and uniqueness near smooth
nondegenerate configurations using Nash--Moser theory~\cite{Donaldson,Hamilton}.
One might expect Nash--Moser theory to be necessary for this problem.
In this paper, however, we develop a method for solving it using only
the ordinary implicit function theorem for Banach spaces.

Related derivative-loss problems were addressed using Nash--Moser theory in
the deformation of minimal submanifolds with cylindrical tangent
cones~\cite{MazzeoParkerMinimal} and in the study of harmonic multi-valued
1-forms and branched special Lagrangian deformations~\cite{HeRzemienieckiWalpuski}.
It would be interesting to explore whether our approach allows these problems
to be treated using the Banach implicit function theorem instead of Nash--Moser iteration.

To start, let \(\mathcal I\to M\setminus\Sigma\)
be a flat real line bundle with meridional monodromy \(-1\).
For a smooth metric \(g\) on \(M\), each class
\([\omega]\in H^1(M\setminus\Sigma;\mathcal I)\) has a unique smooth
\(\mathcal I\)-valued \(L^2\)-harmonic representative \(\omega\) on
\(M\setminus\Sigma\):
\(d\omega=d_g^*\omega=0\), \(\omega\in L^2\); see
Donaldson~\cite[Section~4]{Donaldson} and \cite{HeSpecialLagrangian}.
On functions, we use
\(\Delta_g=\operatorname{div}_g d=-d_g^*d\). We omit the metric \(g\)
from the notation when unambiguous.

Locally, one can write \(\omega=du\), and \(u\) defines a global section
of a flat affine line bundle modelled on \(\mathcal I\), canonically
\(\mathcal I\)-valued near \(\Sigma\). We call \(u\) the potential of
\(\omega\). We regard the normal bundle \(N\) as a complex line bundle
whose half-integer powers are determined by \(\mathcal I\) near \(\Sigma\).
In local normal coordinates \((y,z)\) for \(g\), with
\(z=re^{i\theta}\), Donaldson~\cite[Section~4]{Donaldson} gave
\[
 u=\operatorname{Re}(Az^{1/2}+Bz^{3/2})
       -\frac12\operatorname{Re}(Az^{1/2})
                 \operatorname{Re}(\bar\mu z)+O(r^{5/2}).
\]
This expansion defines the first and second asymptotic coefficients
\(A\in\Gamma(N^{-1/2})\) and \(B\in\Gamma(N^{-3/2})\).
Here \(\mu\) is the mean curvature vector of \(\Sigma\).

The difficulty in applying the ordinary implicit function theorem is the
natural loss of derivatives when the branch set moves.
At a nondegenerate solution, \(A=0\) and \(B\) is nowhere vanishing.
The formal derivative of \(A\) with respect to a normal deformation of
\(\Sigma\) was given in~\cite[Section~5.1]{Donaldson}:
\[
 \left.\frac{\delta A}{\delta\Sigma}\right|_{A=0}(v)
 =\frac32 Bv,\qquad v\in\Gamma(N).
\]
Although \(v\in H^s(\Sigma;N)\) determines the deformation of
\(\Sigma\), we still need to extend \(v\) to a vector field on \(M\)
to carry out the analysis. If \(v\in H^s(\Sigma)\) is
extended to be constant in the normal direction, the pulled-back equation
contains second tangential derivatives of \(v\). These belong only to
\(H^{s-2}(\Sigma)\), whereas the Banach implicit function theorem requires
\(H^{s-3/2}(\Sigma)\). The constant extension therefore falls short by half a derivative;
compare~\cite[Remark~5.7]{Donaldson}.

The same difficulty also appears in the classical trace theorem.
For a smooth hypersurface \(Y\subset M\), restriction maps \(H^s(M)\)
to \(H^{s-1/2}(Y)\). In local tubular coordinates \((y,t)\), with signed
normal coordinate \(t\), the naive extension \(a(y)\mapsto\chi(t)a(y)\),
where \(\chi=1\) near zero, is a right inverse on smooth functions but
gains no tangential regularity. It therefore does not extend to a bounded
right inverse from \(H^{s-1/2}(Y)\) to \(H^s(M)\). A standard remedy is
to use \(\chi(t)S_{|t|}(a)\), smoothing tangentially at the scale of the
normal distance \(|t|\); see~\cite{Beale1984} for a classical example.

This motivates the first key ingredient of our proof.
In our setting, the coefficients \(A\) and \(B\) may also be viewed
heuristically as traces along \(\Sigma\). Extracting the coefficient of
\(r^\nu\) formally costs \(\nu\) derivatives, followed by the half-derivative
loss of restriction to \(r=0\). Starting at order \(s\), this suggests \(H^{s-1}\) regularity for
\(A\) and \(H^{s-2}\) for \(B\). Although this count is heuristic,
it points to the same
derivative-loss issue as the classical trace problem, which we address
by tangential smoothing at the radial scale.
A similar tangential smoothing technique has also appeared in Parker's gluing construction
for \(\mathbb Z/2\mathbb Z\)-harmonic spinors and Seiberg--Witten
monopoles~\cite[Section~7]{ParkerGluing}.

A further difficulty comes from the singular normal Hessian and the radial
weights in the residual norm. The normal Hessian of
\(\operatorname{Re}(Bz^{3/2})\) has size \(O(r^{-1/2})\), but its
Euclidean trace in the normal part of the Laplacian vanishes.
The second key ingredient of our proof is to extend the deformation
in a way that preserves this cancellation. Such
normal-isometric deformations also appeared in Donaldson's
lectures~\cite[Section~3]{DonaldsonLectures} in the Nash--Moser setting.
However, our deformation diffeomorphisms must be carefully constructed to
preserve this normal-isometric structure while incorporating the tangential smoothing.

Finally, applying the implicit function theorem at a fixed sufficiently
high Sobolev order \(s\) guarantees only finite regularity. We must still
prove that smooth data give smooth solutions on the same parameter
neighborhood. The last key ingredient of our proof is to combine the
flow-parameter method with uniqueness at a second, lower Sobolev order.
This allows us to recover tangential derivatives of \(v\) by varying
the metric along flows.

\subsection{Geometric setup and main results}
\label{subsec:geometric-setup}

We are interested in nonzero \(\mathbb Z/2\mathbb Z\)-harmonic 1-forms
satisfying \(\omega,\nabla\omega\in L^2\). For smooth \(\Sigma\),
this means \(A=0\). It also means
\(|\omega|=O(r^{1/2})\), and \(|\omega|\) extends continuously by zero
across \(\Sigma\)~\cite[Section~1]{HeParkerWalpuski}.
Throughout this paper, we use the term ``nondegenerate \(\mathbb Z/2\mathbb Z\)-harmonic 1-form''
to mean a \(\mathbb Z/2\mathbb Z\)-harmonic 1-form with \(A=0\)
and \(B\) nowhere vanishing, where ``nondegenerate'' refers to \(B\)
being nowhere vanishing.

Fix a smooth reference metric \(g_0\) and a class
\(\kappa_0\in H^1(M\setminus\Sigma;\mathcal I)\) whose
\(\mathbb Z/2\mathbb Z\)-harmonic representative \(\omega_0\) is nondegenerate.
We use \(g_0\) to define fixed Banach-space norms unless otherwise specified.

Let \(v\) be a sufficiently small section of \(N\), and let \(\exp\)
be the exponential map of \(g_0\).
Then a deformation of \(\Sigma\) generated by \(v\) can be written as
\[
 \Sigma_v=\{\exp_y(v(y)):y\in\Sigma\}.
\]
The local system and cohomology classes are transported by isotopies
taking \(\Sigma\) to \(\Sigma_v\).

Put \(d=n-2\), fix \(s>d/2+9/2\) with \(s-3/2\in\mathbb Z\),
and choose a sufficiently large integer \(m\) depending on \(s\).
We use the Sobolev space \(H^s(\Sigma;N)\) for \(v\).
We also let the metric \(g\) vary in
\(\mathcal C^m(M;\operatorname{Sym}^2T^*M)\).
All neighborhoods below are taken in the corresponding norm topologies.

Use the normal exponential map of \(g_0\) to fix a tubular neighborhood
of \(\Sigma\). Let \(r\) be the normal radius, extended positively and
smoothly over the complement of the tube. In local tubular coordinates
\((y,r,\theta)\), with \(y=(y_1,\ldots,y_{n-2})\) on \(\Sigma\) and
\(z=re^{i\theta}\), the \(\mathrm b\)-vector fields and edge vector fields
are locally generated by
\[
 \mathcal V_{\mathrm b}:
 \quad r\partial_r,\ \partial_\theta,\ \partial_{y_j};
 \qquad
 \mathcal V_{\mathrm e}:
 \quad r\partial_r,\ \partial_\theta,\ r\partial_{y_j}.
\]
For nonnegative integers \(p,q\), define the mixed and weighted
Sobolev norms on sections of \(\mathcal I\) by
\[
 \|u\|_{H_{\mathrm e,\mathrm b}^{p,q}}^2
   =\sum_{|I|\leq p,\,|J|\leq q}
       \|X_{\mathrm e,I}X_{\mathrm b,J}u\|_{L^2}^2,
 \qquad
 \|u\|_{r^\delta H_{\mathrm e,\mathrm b}^{p,q}}
   =\|r^{-\delta}u\|_{H_{\mathrm e,\mathrm b}^{p,q}}.
\]
Here \(X_{\mathrm e,I}\) and \(X_{\mathrm b,J}\) denote products of
edge vector fields and \(\mathrm b\)-vector fields, respectively.

We use \(H_{\mathrm b}^\infty=\bigcap_{k\geq0}H_{\mathrm e,\mathrm b}^{0,k}\).
Define the graph space
\[
 \mathcal D_s=
 \bigl\{u\in rH_{\mathrm e,\mathrm b}^{2,s-3/2}(\mathcal I):
       \Delta_{g_0}u\in rH_{\mathrm e,\mathrm b}^{0,s-3/2}(\mathcal I)
 \bigr\},
\]
with the graph norm. In Section~\ref{sec:preliminaries}, we show that
the coefficient \(A\) extends boundedly to \(\mathcal D_s\)
(cf.\ Proposition~\ref{prop:strong-A}); its kernel
\(\ker A\) is a closed subspace with the inherited graph norm.

The following theorem is the main result of this paper.

\begin{theorem}\label{thm:analytic-main}
Under the above assumptions, there are open neighborhoods
\(\mathcal U\subset\mathcal C^m(M;\operatorname{Sym}^2T^*M)\) of \(g_0\),
\(\mathcal K\subset H^1(M\setminus\Sigma;\mathcal I)\) of \(\kappa_0\),
and \(\mathcal O\subset H^s(\Sigma;N)\oplus\ker A\) of zero,
and a \(\mathcal C^1\) map
\[
 \mathcal F:\mathcal U\times\mathcal K\times\mathcal O
       \longrightarrow rH_{\mathrm e,\mathrm b}^{0,s-3/2}(\mathcal I)
\]
with the following properties:
\begin{enumerate}[label=\textup{(\roman*)}]
\item Writing \(e=(v,h)\), we have \(\mathcal F(g_0,\kappa_0;0)=0\),
and \(D_e\mathcal F(g_0,\kappa_0;0)\) is a bounded Banach-space
isomorphism from \(H^s(\Sigma;N)\oplus\ker A\) onto
\(rH_{\mathrm e,\mathrm b}^{0,s-3/2}(\mathcal I)\).
\item The equation \(\mathcal F(g,\kappa;v,h)=0\) means that
\(dh+\omega_0\), after adding the chosen smooth representative of
\(\kappa-\kappa_0\) and transporting to the deformed complement,
gives the unique nondegenerate \(\mathbb Z/2\mathbb Z\)-harmonic
1-form with branch set \(\Sigma_v\) in the transported cohomology
class \(\kappa\).
\end{enumerate}

As a consequence of the Banach implicit function theorem, there is a
\(\mathcal{C}^1\) solution map
\[
 e:\mathcal U\times\mathcal K\longrightarrow\mathcal O,
 \qquad e(g,\kappa)=(v(g,\kappa),h(g,\kappa)),\qquad e(g_0,\kappa_0)=0.
\]
For every \((g,\kappa)\in\mathcal U\times\mathcal K\), the state
\(e(g,\kappa)\) is the unique zero of \(\mathcal F(g,\kappa;\cdot)\) in
\(\mathcal O\).
In particular, the deformation represented by \(v(g,\kappa)\in\mathcal G\)
is unique among configurations \((v,h)\in\mathcal O\), and the map
\[
 (g,\kappa)\longmapsto v(g,\kappa)\in\mathcal G
\]
is \(\mathcal{C}^1\), where
\(\mathcal G=\{v\in H^s(\Sigma;N):\|v\|_{H^s(\Sigma)}<\delta\}\) is a
fixed sufficiently small ball.
\end{theorem}

Although Theorem~\ref{thm:analytic-main} constructs the solution at a fixed
finite Sobolev order \(s\), applying the implicit function theorem again
at successively higher orders may cause the parameter neighborhoods to
shrink. The next theorem shows that smooth data yield a smooth branch set
and smooth asymptotic coefficients on a single parameter neighborhood
chosen at the outset.

\begin{theorem}\label{thm:regularity}
Fix \(s\) sufficiently large and choose sufficiently small neighborhoods
\(\mathcal U\) and \(\mathcal K\) as in Theorem~\ref{thm:analytic-main}.
If the input metric \(g\in\mathcal U\) is smooth, then for every
\(\kappa\in\mathcal K\) the output \(v\) is smooth, so the branch set
\(\Sigma_v\) is smooth. In genuine \(g\)-normal coordinates
\((y,z)=(y,re^{i\theta})\) along \(\Sigma_v\), the potential \(u\)
of the resulting harmonic 1-form has the full asymptotic expansion
\begin{equation}\label{eq:intro-expansion}
 u\sim\sum_{j\geq0}r^{3/2+j}
            \sum_{\ell=0}^{j}(\log r)^\ell u_{j,\ell}(y,\theta),
\end{equation}
with smooth coefficients and leading term \(\operatorname{Re}(Bz^{3/2})\),
where \(B\) is nowhere vanishing. The expansion holds to
arbitrary order, with remainder estimates preserved by repeated
application of \(r\partial_r\), \(\partial_\theta\), and tangential
derivatives along \(\Sigma_v\).

For every smooth finite-dimensional family \((g_t,\kappa_t)\) in
\(\mathcal U\times\mathcal K\), with \(g_t(x)\) smooth jointly in \(t\)
and \(x\), the solution, its asymptotic coefficients, and finite remainders
depend smoothly on \(t\) in their corresponding fixed higher norms.
The parameter neighborhood does not shrink as the
regularity order increases.
\end{theorem}

\begin{remark}\label{rem:related-regularity}
For a harmonic potential with \(A=0\), a unique expansion of the form
\eqref{eq:intro-expansion}, with smooth coefficients, holds in normal
coordinates for a smooth metric \(g\); see \cite{Mazzeo,MazzeoVertman}
and \cite[Theorem~A.4]{HeSpecialLagrangian}.
The remainder after retaining the terms with \(j\leq N\)
belongs to \(r^{N+3}H_{\mathrm b}^{\infty}\) for every \(N\geq0\).
Analogous smoothness and expansion results appeared in Parker's study
of \(\mathbb Z/2\mathbb Z\)-harmonic spinors~\cite{Parker}; see also
\cite{BeraWalpuski2025}.
He, Parker, and Walpuski also gave a three-dimensional formulation in terms of
harmonic 1-forms~\cite[Theorem~1.9 and Remark~1.11]{HeParkerWalpuski}.
\end{remark}

Theorems~\ref{thm:analytic-main} and~\ref{thm:regularity} together recover
Donaldson's deformation theorem~\cite[Theorem~1.1]{Donaldson} as a corollary.

\noindent\textbf{Convention:} We write \(\lesssim\) for an inequality up to
a fixed constant, and \(\asymp\) for inequalities in both directions.
\subsection*{Acknowledgement}
The author thanks Siqi He for many helpful discussions.
In particular, he offered many valuable suggestions on the manuscript
and even helped revise a previous version of this paper.
This paper could not have been completed without his help.

The author also thanks the participants of the reading seminar on
Hamilton's work on the Nash--Moser theorem at the Morningside Center
of Mathematics, Chinese Academy of Sciences, including Yuchen Bi,
Jiahuang Chen, Siqi He, Guohan Qiu, Jian Wang, and Jinmin Wang,
for many helpful discussions. Through this seminar, the author studied
Nash--Moser theory in depth and formulated the question addressed
in this paper.

The author is also grateful for the opportunities to teach analysis courses and
participate in many reading seminars at Tsinghua University over the past two years.
Many of the analytical
techniques used in this paper grew out of his preparation for these courses and seminars.

The author is supported by a start-up fund from Tsinghua University.

\subsection*{Disclaimer of AI usage}
This paper was written with the assistance of generative AI, whose
influence on the project was both positive and negative, though perhaps positive overall.

On the positive side, many technical details were originally supplied by AI
(and carefully checked by the author). In particular, GPT-6 Astra suggested the Littlewood--Paley
decomposition argument used in
an earlier proof of Theorem~\ref{thm:regularity}.
Without this suggestion, the author would have remained stuck for a long time.
The proofs of several other lemmas were also originally generated by AI,
though most were overly cumbersome and were replaced by the author's reconstructions.
Nevertheless, the author learned a great deal through conversations with GPT models,
and these exchanges in turn inspired the formulation of many analytical estimates.

On the negative side, GPT 5.6 Sol and later GPT-6 Astra previously strongly
discouraged the project, arguing that Nash--Moser theory was indispensable and that
the proposed approach could not succeed. This nearly led the author
to abandon the project. Siqi He's encouragement helped the author
persevere.

Other models, such as Gemini Argon and DeepSeek V4.1 Flash 1017, were also
used to assist with language modification and \LaTeX{} code generation.

The human author takes full responsibility for all mathematical claims
and for the writing of the paper.

\noindent\textbf{Note on the revision.}\enspace After the first version of this paper appeared on arXiv, discussions
with GPT-6.3 Astra helped the author simplify several arguments.
In this revision, the proof of Theorem~\ref{thm:regularity} uses
uniqueness at a lower Sobolev order to avoid the Littlewood--Paley
argument. In Appendix~\ref{sec:model-bessel}, a Fourier multiplier
argument and an energy estimate replace the explicit calculations
with Bessel functions.
\section{Analytic foundations for \texorpdfstring{\(\mathbb Z/2\mathbb Z\)}{Z/2Z}-harmonic 1-forms}\label{sec:preliminaries}

This section develops the elliptic estimates and coefficient maps
needed below, following Mazzeo~\cite{Mazzeo},
Mazzeo--Vertman~\cite{MazzeoVertman}, and Donaldson~\cite{Donaldson}
(see also Usula~\cite{UsulaThesis}).

\subsection{Elliptic estimates and radial smoothing}
\label{sec:setup}

Choose \(r_0>0\) so that \(\{r<2r_0\}\) lies in the fixed tubular
neighborhood, and set \(U_\Sigma\coloneqq\{0<r<r_0\}\).
Write \(\operatorname{Diff}_{\mathrm b}^2\) and \(\operatorname{Diff}_{\mathrm e}^2\)
for differential operators of order at most two generated by
\(\mathcal V_{\mathrm b}\) and \(\mathcal V_{\mathrm e}\), respectively,
with coefficients extending smoothly to \(r=0\) in polar coordinates.

\begin{proposition}[cf.\ \cite{Mazzeo}]\label{prop:central}
For the fixed smooth metric \(g_0\) and every nonnegative integer \(q\),
\begin{equation}
 \Delta_{g_0}:r\Hmix{2}{q}
       \longrightarrow r^{-1}\Hmix{0}{q}
 \quad\hbox{is a bounded isomorphism}.
\end{equation}
\end{proposition}

\begin{proof}
First take \(q=0\). For \(u\in\mathcal{C}_c^\infty(\mathcal I)\), we have
\begin{equation}
 \|u/r\|_{L^2(U_\Sigma)}
       +\|u\|_{L^2}
       \leq C\|du\|_{L^2}.                    \label{eq:hardy}
\end{equation}
In fact, for \(u\in\mathcal{C}_c^\infty(\mathcal I)\), the monodromy of
\(\mathcal I\) gives \(\displaystyle \int_0^{2\pi}|u|^2\dd\theta\leq
4\int_0^{2\pi}|\partial_\theta u|^2\dd\theta\). Therefore,
\[
 \int_{U_\Sigma}\frac{|u|^2}{r^2}\dd V
 \leq C\int_{U_\Sigma}\frac{|\partial_\theta u|^2}{r^2}\dd V
 \leq C\int_{U_\Sigma}|du|^2\dd V.
\]
The global Poincar\'e bound
\(\|u\|_{L^2}\leq C\|du\|_{L^2}\) follows by the usual
compactness argument.
See Taubes--Wu~\cite{TaubesWuTopological} for similar arguments.

By \eqref{eq:hardy} and Riesz representation on the completion
of \(\mathcal{C}_c^\infty(\mathcal I)\) in the norm \(\|du\|_{L^2}\),
we obtain a unique weak solution \(u\) for every \(f\in r^{-1}L^2\), satisfying
\begin{equation}
 \|du\|_{L^2}
       +\|u\|_{rL^2}
       \leq C\|f\|_{r^{-1}L^2}.                    \label{eq:central-energy}
\end{equation}
The edge derivatives are invariant under rescaling. The standard elliptic
estimate after rescaling~\cite[Section 3]{Mazzeo} gives, for each fixed
\(\delta\),
\begin{equation}
 \|u\|_{r^\delta H_{\mathrm e,\mathrm b}^{2,0}}
 \leq C_\delta\bigl(\|r^2\Delta_{g_0} u\|_{r^\delta L^2}
                        +\|u\|_{r^\delta L^2}\bigr).       \label{eq:edge-local}
\end{equation}

Combining \eqref{eq:central-energy} and \eqref{eq:edge-local} upgrades
the unique weak solution to \(rH_{\mathrm e,\mathrm b}^{2,0}\), with
\(\|u\|_{rH_{\mathrm e,\mathrm b}^{2,0}}\leq C\|r^2\Delta_{g_0} u\|_{rL^2}\),
so \(r^2\Delta_{g_0}:rH_{\mathrm e,\mathrm b}^{2,0}\to rL^2\) is an isomorphism.

For higher mixed orders, commuting the fixed coordinate
\(\mathrm b\)-generators through a second-order edge operator preserves
its edge order, by the product rule. In particular,
\begin{equation}
 [r^2\Delta_{g_0},Q_{\mathrm b}]=\sum_\alpha R_\alpha Q_\alpha,\qquad
 R_\alpha\in\operatorname{Diff}_{\mathrm e}^2,\quad
 |Q_\alpha|<|Q_{\mathrm b}|=j,                                    \label{eq:mixed-commutator}
\end{equation}
where \(Q_{\mathrm b}\in\operatorname{Diff}_{\mathrm b}^j\) is a product of \(j\) of the
above \(\mathrm b\)-generators. A standard commutator argument gives
\(\|u\|_{r\Hmix{2}{q}}\leq C_q\|r^2\Delta_{g_0} u\|_{r\Hmix{0}{q}}\).
\end{proof}
For \(f\in\Gamma(N^\nu)\), \(\nu\in\tfrac12\mathbb Z\), use the
connection \(\nabla\) induced by \(g_0\) to define
\[
 \Lambda\coloneqq(1+\nabla^*\nabla)^{1/2},\qquad
 \|f\|_{H^s(\Sigma)}\coloneqq\|\Lambda^s f\|_{L^2},\qquad s\in\mathbb R.
\]
For \(\nu\in\tfrac12+\mathbb N_0\), define the Fourier coefficient
of an \(\mathcal I\)-valued function \(u\) on \(U_\Sigma\) by
\begin{equation}\label{eq:angular-coefficient}
 u_\nu(r,y)\coloneqq\frac1\pi\int_0^{2\pi}
                  u(y,r,\theta)e^{-i\nu\theta}\dd\theta.
\end{equation}
In compatible local frames, \(u_\nu(r,\cdot)\) is a section of \(N^{-\nu}\).

Via the local diffeomorphism given by the normal exponential map,
the connection \(\nabla\) induces horizontal covariant differentiation
of \(\mathcal I\)-valued functions on \(U_\Sigma\).
We use the same notation \(\nabla,\Lambda\) on \(U_\Sigma\).

Recall \(\mathcal D_s\) from Subsection~\ref{subsec:geometric-setup}
and introduce the weak graph space \(\mathcal E_s\):
\begin{equation}
\begin{aligned}
 \mathcal E_s
   &\coloneqq\{u\in r\Hmix{2}{s-3/2}(\mathcal I):
                          r^2\Delta_{g_0} u\in r^2\Hmix{0}{s-3/2}(\mathcal I)\},\\
 \mathcal D_s
   &\coloneqq\{u\in r\Hmix{2}{s-3/2}(\mathcal I):
                          r^2\Delta_{g_0} u\in r^3\Hmix{0}{s-3/2}(\mathcal I)\},
\end{aligned}
\end{equation}
with norms
\begin{equation}
\begin{aligned}
 \|u\|_{\mathcal E_s}
   &\coloneqq\|u\|_{r\Hmix{2}{s-3/2}}
                         +\|r^2\Delta_{g_0} u\|_{r^2\Hmix{0}{s-3/2}},\\
 \|u\|_{\mathcal D_s}
   &\coloneqq\|u\|_{r\Hmix{2}{s-3/2}}
                         +\|r^2\Delta_{g_0} u\|_{r^3\Hmix{0}{s-3/2}}.
\end{aligned}
\end{equation}

Looking ahead, we summarize the main statements established in the
remainder of this section.
The first asymptotic coefficient extends to a bounded linear map
\[
 A:\mathcal E_s\longrightarrow H^{s-1}(\Sigma;N^{-\frac12}),
\]
whose restriction to \(\mathcal D_s\) is bounded into
\(H^s(\Sigma;N^{-\frac12})\).
On \(\ker A=\{u\in\mathcal D_s:A(u)=0\}\), equipped with the inherited
\(\mathcal D_s\) norm, the second asymptotic coefficient defines a bounded
linear map
\[
 B:\ker A\longrightarrow H^{s-1}(\Sigma;N^{-\frac32}).
\]
There are bounded linear extension operators
\[
 R_A:H^{s-1}(\Sigma;N^{-\frac12})\longrightarrow\mathcal E_s,
 \qquad
 R_B:H^{s-1}(\Sigma;N^{-\frac32})\longrightarrow\ker A,
\]
satisfying \(A R_A=\Id\) and \(B R_B=\Id\). They give the topological
direct-sum decompositions
\[
\begin{aligned}
 \mathcal E_s
 &=R_AH^{s-1}(\Sigma;N^{-\frac12})
       \oplus r^2\Hmix{2}{s-3/2}(\mathcal I),\\
 \ker A
 &=R_BH^{s-1}(\Sigma;N^{-\frac32})
       \oplus r^3\Hmix{2}{s-3/2}(\mathcal I).
\end{aligned}
\]

We construct the extension operators \(R_A\) and \(R_B\) first. A naive extension
\(\operatorname{Re}(a(y)z^\nu)\), with \(\nu=\tfrac12,\tfrac32\),
multiplied by a radial cutoff, does not extend to a bounded map
from \(H^{s-1}(\Sigma;N^{-\nu})\) into the corresponding graph space.
Following the motivation described in Section~\ref{sec:introduction},
we smooth the coefficients tangentially at radial scale \(r\).
Fix \(0<\varepsilon<r_0/2\) and real cutoffs
\(\psi\in \mathcal{C}_c^\infty([0,\varepsilon))\) and
\(\chi\in \mathcal{C}_c^\infty([0,2\varepsilon))\), with \(\psi=1\) near zero
and \(\chi=1\) for \(r\leq\varepsilon\).

\begin{definition}\label{def:smooth-extension}
For each of the bundles \(N,N^{-1/2},N^{-3/2}\), let \((e_k)\) be an
\(L^2\)-orthonormal eigenbasis of \(\Lambda\) with \(\Lambda e_k=\lambda_k e_k\).
For \(f=\sum_k f_k e_k\in H^s(\Sigma)\), define the
\emph{radial smoothing operator} by
\[
 S_r(f)\coloneqq\psi(r\Lambda)f
       =\sum_k\psi(r\lambda_k)f_k e_k,
 \qquad r>0.
\]
\end{definition}

For each \(r>0\), the sum is finite and \(S_r(f)\to f\) in \(H^s(\Sigma)\)
as \(r\downarrow0\). Since \(\Lambda\geq1\), \(S_r(f)\) vanishes for
\(r\geq\varepsilon\). In the fixed normal coordinates
\(z=re^{i\theta}\), define the coefficient extensions
\begin{align}
 (R_Aa)(y,z)
   &\coloneqq\operatorname{Re}\bigl(S_r(a)(y)z^{1/2}\bigr),
       &&a\in H^{s-1}(\Sigma;N^{-\frac12}),               \label{eq:weak-extension}\\
 (R_Bb)(y,z)
   &\coloneqq\operatorname{Re}\bigl(S_r(b)(y)z^{3/2}\bigr),
       &&b\in H^{s-1}(\Sigma;N^{-\frac32}),               \label{eq:smoothed-B-extension}
\end{align}
extended by zero outside the tube.

Near \(\Sigma\), we use the model operator\footnote{%
The shift \(\Lambda^2=1+\nabla^*\nabla\) gives \(\lambda\geq1\),
so the estimates in Appendix~\ref{sec:model-bessel} apply uniformly
even on \(\ker(\nabla^*\nabla)\).
The added term \(-r^2\) is included in the model error and leaves
the indicial roots unchanged. This substantially simplifies the
treatment of the zero eigenspace compared with the Dirac analysis
in \cite[Section~4.3]{Parker}.}
\[
 P\coloneqq(r\partial_r)^2+\partial_\theta^2-r^2\Lambda^2.
\]
Write \(g_0^{NN}\), \(g_0^{TN}\), and \(g_0^{TT}\) for the normal,
mixed, and tangential components of the inverse metric, respectively, and let
\(g_\Sigma\) be the metric induced on \(\Sigma\).
The Fermi-coordinate expansions
\(g_0^{NN}=I+O(r^2)\), \(g_0^{TN}=O(r)\), and
\(g_0^{TT}=g_\Sigma^{-1}+O(r)\) give
\[
 r^2\Delta_{g_0}-P=rR_{\mathrm e},\qquad R_{\mathrm e}\in\operatorname{Diff}_{\mathrm e}^2,
\]
with smooth coefficients. For the fixed collar cutoff \(\chi\),
\begin{equation}
 P(\chi u)=\chi r^2\Delta_{g_0} u-\chi rR_{\mathrm e}u+[P,\chi]u.
                                                        \label{eq:weak-compare}
\end{equation}

For a family of sections \(f(r,y)\) over \(\Sigma\), set
\[
 \|f\|_{L^2_rH^s}^2
   \coloneqq\int_0^{2\varepsilon}\|f(r,\cdot)\|_{H^s(\Sigma)}^2\dd r.
\]

\begin{samepage}
The following estimates will be used both for the coefficient maps
and for the deformations in Section~\ref{sec:smoothing-transport}.

\begin{lemma}\label{lem:spectral-multipliers}
For \(f\in\Gamma(N^\nu)\) with \(\nu=1,-\frac12,-\frac32\),
the following estimates hold.
\begin{enumerate}[label=\textup{(\roman*)}]
\item For \(s,p\in\mathbb R\) and \(\ell\in\mathbb N_0\), we have
\begin{align}
 \|r^p(r\partial_r)^\ell S_r(f)\|_{L^2_rH^s}
 &\lesssim\|f\|_{H^{s-p-1/2}(\Sigma)},
                                                        \label{eq:profile}\\
 \sup_{0<r<2\varepsilon}
 \|r^p(r\partial_r)^\ell S_r(f)\|_{H^s(\Sigma)}
 &\lesssim\|f\|_{H^{s-p}(\Sigma)},                             \label{eq:profile-sup}
\end{align}
where, for \(\ell=0\), the respective ranges are \(p>-1/2\)
and \(p\geq0\). For \(\ell\geq1\), both hold for every \(p\).
\item For \(s-3/2\in\mathbb N_0\),
\(a\in H^{s-1}(\Sigma;N^{-\frac12})\), and
\(b\in H^{s-1}(\Sigma;N^{-\frac32})\), the coefficient extensions satisfy
\[
 \begin{aligned}
 \|R_Aa\|_{r\Hmix{2}{s-1/2}}
   +\|PR_Aa\|_{r^2\Hmix{0}{s-3/2}}
     &\lesssim\|a\|_{H^{s-1}(\Sigma)},\\
 \|R_Bb\|_{r^2\Hmix{2}{s-3/2}}
   +\|PR_Bb\|_{r^3\Hmix{0}{s-3/2}}
     &\lesssim\|b\|_{H^{s-1}(\Sigma)}.
 \end{aligned}
\]
\end{enumerate}
\end{lemma}
\end{samepage}

\begin{proof}
For \textup{(i)}, spectral orthogonality gives, at each fixed \(r>0\),
\[
 \|S_r(f)\|_{H^s(\Sigma)}^2
 =\sum_k\lambda_k^{2s}|f_k|^2|\psi(r\lambda_k)|^2.
\]
Applying \((r\partial_r)^\ell\) to the spectral
expansion, integrating the squared \(H^s\) norm against \(r^{2p}\dd r\),
and setting \(t=r\lambda_k\) gives
\[
 \|r^p(r\partial_r)^\ell S_r(f)\|_{L^2_rH^s}^2
 =\sum_k\lambda_k^{2s-2p-1}|f_k|^2
  \int_0^\infty t^{2p}|(t\partial_t)^\ell\psi(t)|^2\dd t.
\]
The integral is finite for \(p>-1/2\) when \(\ell=0\), and for every
\(p\) when \(\ell\geq1\), since \((t\partial_t)^\ell\psi(t)\) vanishes
near zero. The same rescaling gives the supremum estimate from the
boundedness of \(t^p(t\partial_t)^\ell\psi(t)\) in the stated range.

For \textup{(ii)}, take \(f\in\Gamma(N^{-\nu})\),
\(\nu\in\{\tfrac12,\tfrac32\}\). Note that \(|z^\nu|=r^\nu\) and
\(\dd V\asymp r\dd r\dd\theta\dd V_\Sigma\).
In the \(r^{\nu+1/2}\)-weighted norm the radial measure thus reduces
to \(\dd r\). Each tangential edge derivative supplies a factor of \(r\),
and \eqref{eq:profile} gives
\[
 \|r^j(r\partial_r)^\ell S_r(f)\|_{L^2_rH^{s-1/2+j}}
 \lesssim_\ell\|f\|_{H^{s-1}(\Sigma)},\qquad j=0,1,2,\quad \ell\geq0.
\]
This gives the extension bounds, including the extra
\(\mathrm b\)-derivative for \(R_Aa\).
Since \((r\partial_r)^2+\partial_\theta^2\) annihilates \(z^\nu\)
and \(\Lambda^2\) commutes with \(S_r\),
\[
 P\operatorname{Re}(z^\nu S_r(f))
 =\operatorname{Re}\!\left[
 z^\nu\bigl((r\partial_r)^2S_r(f)
       +2\nu\,r\partial_rS_r(f)-r^2S_r(\Lambda^2f)\bigr)\right].
\]
Apply \textup{(i)} with \(p=-1\) to the first two terms and
\(p=1\) to the term involving \(\Lambda^2f\).
The negative weight is admissible because the first two terms contain
at least one \(r\partial_r\), and further radial derivatives preserve
this property. Together with the tangential \(H^{s-3/2}\) control,
this bounds the \(r^{\nu+3/2}\Hmix{0}{s-3/2}\) norm by
\(C\|f\|_{H^{s-1}(\Sigma)}\), proving \textup{(ii)}.
\end{proof}

\begin{corollary}\label{cor:smoothing-flatness}
For \(v\in \mathcal{C}^\infty(\Sigma;N^\nu)\), with
\(\nu\in\{1,-\tfrac12,-\tfrac32\}\), and every
\(k,\ell,j\in\mathbb N_0\), we have
\[
 \|\partial_r^k(S_r(v)-v)\|_{\mathcal{C}^\ell(\Sigma)}
 =O(r^j)
 \qquad (r\downarrow0).
\]
In particular, \(S_r(v)-v\) extends smoothly to \(r=0\), with all
tangential and radial derivatives vanishing there.
\end{corollary}

\begin{proof}
Since \(\psi=1\) near zero, \(S_r(v)-v\) has spectral support
in \(\lambda\geq c/r\); the same is true after radial
differentiation. Thus, for every fixed
\(q\in\mathbb R\) and nonnegative integers \(k,j\),
\[
 \|\partial_r^k(S_r(v)-v)\|_{H^q(\Sigma)}
 \leq C_{q,k,j}r^j\|v\|_{H^{q+k+j}(\Sigma)}.
\]
Choosing \(q>\ell+\dim\Sigma/2\), Sobolev embedding gives the
stated estimate.
\end{proof}

\subsection{The \texorpdfstring{\(A\)-term}{A-term} and the weak graph decomposition}
\label{sec:weak-graph}

Recall from Section~\ref{sec:introduction} that the
\(\mathbb Z/2\mathbb Z\)-harmonic functions considered there have an expansion
\[
 u=\operatorname{Re}(az^{1/2})+O(r^{3/2}).
\]
The coefficient map \(A\) assigns to \(u\) its leading coefficient
\(a\). We extend this map to the weak graph space \(\mathcal E_s\)
by the following integral formula.

Recall that \(\chi\) is the radial cutoff fixed above, equal to one
near \(r=0\).
For \(u\in \mathcal E_s\), \eqref{eq:weak-compare} gives
\(P(\chi u)\in r^2\Hmix{0}{s-3/2}\). We set
\begin{equation}\label{eq:weak-spectral}
 A(u)\coloneqq -\int_0^\infty r^{-3/2}e^{-r\Lambda}
              \bigl(P(\chi u)\bigr)_{1/2}(r)\dd r.
\end{equation}
Here \((P(\chi u))_{1/2}\) denotes the Fourier coefficient
at frequency \(1/2\), defined in \eqref{eq:angular-coefficient}.
The integral converges absolutely in \(H^{s-3/2}(\Sigma)\), since
\(r^{-3/2}(P(\chi u))_{1/2}\in L^2_rH^{s-3/2}\) has bounded radial
support.

Compare \eqref{eq:weak-spectral} with Donaldson's formula in
\cite[Section~2]{Donaldson}. A single boundary identity recovers both
asymptotic coefficients. For each eigenvalue \(\lambda\) of \(\Lambda\),
set \(D=r\partial_r\) and
\[
 K(r)=r^{-\nu}\rho(r\lambda),\qquad
 \rho(t)=
 \begin{cases}
  e^{-t} & \nu=\tfrac12,\\
  (1+t)e^{-t} & \nu=\tfrac32 .
 \end{cases}
\]
In either case \((D^2-\nu^2-\lambda^2r^2)K=0\). For the corresponding
radial coefficient \(w\) of \(\chi u\), integration by parts gives
\[
 \int_0^\infty K(D^2-\nu^2-\lambda^2r^2)w\,\frac{\dd r}{r}
   =\bigl[KDw-wDK\bigr]_0^\infty
\]
whenever the limit at zero exists, since \(w\in H^2_{\mathrm{loc}}(0,\infty)\)
vanishes for large \(r\). For the difference of two cutoffs both
boundary terms vanish. If \(w=r^\nu c+o(r^\nu)\) and
\(Dw=\nu r^\nu c+o(r^\nu)\) as \(r\downarrow0\), then
\(K\sim r^{-\nu}\) and \(DK\sim-\nu r^{-\nu}\), so the integral
equals \(-2\nu c\). Thus \eqref{eq:weak-spectral} is independent of
\(\chi\) and recovers \(a\) for a polyhomogeneous \(u\) with smooth
leading term \(\operatorname{Re}(az^{1/2})\).
For weak asymptotic expansions with Sobolev leading coefficients
in the twisted Dirac setting, see Haydys--Mazzeo--Takahashi~\cite[Propositions~3.21 and~3.31]{Mazzeo-Takahashi-Haydys}.
\begin{theorem}\label{lem:weak-trace}
The coefficient map \(A:\mathcal E_s\to H^{s-1}(\Sigma;N^{-\frac12})\)
is bounded, with bounded right inverse \(R_A\) from \eqref{eq:weak-extension}
and kernel
\begin{equation}\label{eq:weak-kernel}
 \ker(A|_{\mathcal E_s})=r^2\Hmix{2}{s-3/2}(\mathcal I).
\end{equation}
Thus every \(u\in\mathcal E_s\) has the unique decomposition
\[
 u=R_A(A(u))+h,\qquad h\in r^2\Hmix{2}{s-3/2}(\mathcal I),
\]
satisfying
\begin{equation}\label{eq:weak-splitting}
 \|u\|_{\mathcal E_s}
 \asymp\|A(u)\|_{H^{s-1}(\Sigma)}+\|h\|_{r^2\Hmix{2}{s-3/2}}.
\end{equation}
\end{theorem}

\begin{proof}
We first record a spectral estimate for both coefficient maps.
Let \(p=0,1\) and let \(\rho(t)=e^{-t}\) or \((1+t)e^{-t}\).
For \(f\in L^2_rH^k\) on either \(N^{-1/2}\) or \(N^{-3/2}\),
with the Sobolev norms defined by \(\Lambda\), we have
\begin{equation}\label{eq:trace-integral}
 \left\|\int_0^{2\varepsilon} r^p\rho(r\Lambda)f(r)\dd r\right\|_{H^{k+p+1/2}(\Sigma)}
 \leq \|t^p\rho(t)\|_{L^2(0,\infty)}\,\|f\|_{L^2_rH^k}.
\end{equation}
Indeed, on each eigenspace of \(\Lambda\) with eigenvalue \(\lambda\geq1\),
Cauchy--Schwarz in \(r\) gives the factor
\[
 \|r^p\rho(r\lambda)\|_{L^2(0,2\varepsilon)}
 \leq \|r^p\rho(r\lambda)\|_{L^2(0,\infty)}
 =\lambda^{-p-1/2}\|t^p\rho(t)\|_{L^2(0,\infty)}.
\]
Squaring and summing with the Sobolev weights proves \eqref{eq:trace-integral}.
Applying it to \eqref{eq:weak-spectral} with \(p=0\), \(\rho(t)=e^{-t}\),
and using \eqref{eq:weak-compare}, we obtain
\[
 \|A(u)\|_{H^{s-1}(\Sigma)}
 \leq\tfrac1{\sqrt2}\bigl\|r^{-3/2}(P(\chi u))_{1/2}\bigr\|_{L^2_rH^{s-3/2}}
 \lesssim\|u\|_{\mathcal E_s}.
\]

Next, we identify the kernel of \(A\).
Since \(P\in\operatorname{Diff}_{\mathrm e}^2\) and \(\chi\) is smooth,
the preceding Cauchy--Schwarz estimate at mixed order zero gives
\[
 \|A(v)\|_{H^{1/2}(\Sigma)}
 \lesssim\|P(\chi v)\|_{r^2L^2}
 \lesssim\|v\|_{r^2\Hmix{2}{0}}.
\]
The radial identity above gives \(A(v)=0\) for
\(v\in\mathcal C_c^\infty(M\setminus\Sigma;\mathcal I)\).
By density, \(A=0\) on \(r^2\Hmix{2}{0}(\mathcal I)\), hence on
\(r^2\Hmix{2}{q}(\mathcal I)\) for every integer \(q\geq0\).

Conversely, let \(u\in\mathcal E_s\) satisfy \(A(u)=0\).
Using the tubular identification, extend \(\chi u\) and \(P(\chi u)\)
by zero to \(N\setminus\Sigma\). We have \(\chi u\in rL^2\) and
\(P(\chi u)\in r^2L^2\) by \eqref{eq:weak-compare}, while
\eqref{eq:weak-spectral} gives the moment condition in
Proposition~\ref{prop:model-weighted-estimates}\textup{(i)} in Appendix~\ref{sec:model-bessel}.
Since the model and reference volume forms are comparable on the tube,
that proposition and the rescaled elliptic estimate \eqref{eq:edge-local}
for \(P\) give
\[
 \|\chi u\|_{r^2\Hmix{2}{0}}
 \leq C\bigl(\|P(\chi u)\|_{r^2L^2}
                    +\|\chi u\|_{r^2L^2}\bigr)
 \leq C\|P(\chi u)\|_{r^2L^2}.
\]
The commutator argument of Proposition~\ref{prop:central}, with the same
local generators, also applies to the second-order edge operator \(P\).
The \(q=0\) estimate and \eqref{eq:mixed-commutator}, applied to local
difference quotients of iterated \(\mathrm b\)-derivatives of \(\chi u\),
give uniform bounds at each successive mixed order. These quotients lie
in \(r^2\Hmix{2}{0}\), so their \(A\)-coefficient vanishes by the
inclusion proved above. Passing to weak limits and using
\eqref{eq:weak-compare} inductively yields
\[
 \|\chi u\|_{r^2\Hmix{2}{s-3/2}}\leq C\|u\|_{\mathcal E_s}.
\]
On the support of \(1-\chi\), the weights \(r\) and \(r^2\) are
equivalent, so the graph norm already controls \((1-\chi)u\)
at the required mixed order. This proves \eqref{eq:weak-kernel}.

We next verify that \(R_A\) is a bounded right inverse and derive the decomposition.
Recall \(R_Aa=\operatorname{Re}(S_r(a)z^{1/2})\) from
\eqref{eq:weak-extension}. Since \(r^2\Delta_{g_0}-P\in r\operatorname{Diff}_{\mathrm e}^2\),
Lemma~\ref{lem:spectral-multipliers}\textup{(ii)} gives
\[
 \|R_Aa\|_{\mathcal E_s}
 \lesssim \|R_Aa\|_{r\Hmix{2}{s-3/2}}
          +\|P(R_Aa)\|_{r^2\Hmix{0}{s-3/2}}
 \lesssim \|a\|_{H^{s-1}(\Sigma)}.
\]
For a finite spectral sum \(a\), we have \(S_r(a)=a\) for all
sufficiently small \(r\), so \(R_Aa=\operatorname{Re}(az^{1/2})\)
near \(r=0\). The coefficient identification above gives
\(A(R_Aa)=a\), which extends to every
\(a\in H^{s-1}(\Sigma)\) by density and boundedness of \(A\) and \(R_A\).
Together with \eqref{eq:weak-kernel}, this proves the unique
decomposition and \eqref{eq:weak-splitting}.
\end{proof}

On the strong graph space \(\mathcal D_s\subset\mathcal E_s\), the extra
radial weight in \(r^2\Delta_{g_0} u\in r^3\Hmix{0}{s-3/2}\) improves the regularity
of \(A(u)\) by one derivative:

\begin{proposition}\label{prop:strong-A}
For \(u\in\mathcal D_s\), we have
\begin{equation}
 A(u)\in H^s(\Sigma;N^{-\frac12}),\qquad
 \|A(u)\|_{H^s(\Sigma)}\leq C\|u\|_{\mathcal D_s}.
\end{equation}
\end{proposition}

\begin{proof}
Since \(\mathcal D_s\subset\mathcal E_s\), Theorem~\ref{lem:weak-trace}
gives \(u=R_Aa+h\), where \(a=A(u)\in H^{s-1}(\Sigma)\),
\(h\in r^2\Hmix{2}{s-3/2}\), and
\[
 \|a\|_{H^{s-1}(\Sigma)}+\|h\|_{r^2\Hmix{2}{s-3/2}}
 \lesssim\|u\|_{\mathcal D_s}.
\]
Recalling \(r^2\Delta_{g_0}-P=rR_{\mathrm e}\) with \(R_{\mathrm e}\in\operatorname{Diff}_{\mathrm e}^2\),
we substitute this decomposition into \eqref{eq:weak-compare} to obtain
\[
 P(\chi u)
 =\bigl(\chi r^2\Delta_{g_0} u-\chi rR_{\mathrm e}h+[P,\chi]u\bigr)-\chi rR_{\mathrm e}R_Aa.
\]
The parenthesized term lies in \(r^3\Hmix{0}{s-3/2}\), since
\([P,\chi]\) is supported away from \(r=0\). The last term has one
less power of \(r\) but one more \(\mathrm b\)-derivative.
Indeed, commuting \(\mathrm b\)-derivatives past edge derivatives
and applying Lemma~\ref{lem:spectral-multipliers}\textup{(ii)} gives
\[
 \|\chi rR_{\mathrm e}R_Aa\|_{r^2\Hmix{0}{s-1/2}}
 \lesssim \|R_Aa\|_{r\Hmix{2}{s-1/2}}
 \lesssim \|a\|_{H^{s-1}(\Sigma)}.
\]
In \eqref{eq:weak-spectral}, write \(r^{-3/2}=r\,r^{-5/2}\) for
the first term. Applying \eqref{eq:trace-integral} with
\(\rho(t)=e^{-t}\) and \((p,k)=(1,s-3/2)\) and \((0,s-1/2)\),
respectively, gives
\[
 \|A(u)\|_{H^s(\Sigma)}
 \lesssim \|u\|_{\mathcal D_s}
 +\|h\|_{r^2\Hmix{2}{s-3/2}}
 +\|a\|_{H^{s-1}(\Sigma)}
 \lesssim\|u\|_{\mathcal D_s}.\qedhere
\]
\end{proof}

\subsection{The \texorpdfstring{\(B\)-term}{B-term} and the strong graph decomposition}

When \(A(u)=0\), the harmonic expansion takes the form
\[
 u=\operatorname{Re}(bz^{3/2})+O(r^{5/2}).
\]
The coefficient map \(B\) assigns to \(u\) the coefficient \(b\).
We extend this map to
\(\ker A=\{u\in\mathcal D_s:A(u)=0\}\)
by the following integral formula.

For \(u\in\ker A\), Theorem~\ref{lem:weak-trace} gives
\(u\in r^2\Hmix{2}{s-3/2}\), so \eqref{eq:weak-compare} places
\(P(\chi u)\) in \(r^3\Hmix{0}{s-3/2}\). We set
\begin{equation}\label{eq:B-trace}
 B(u)\coloneqq -\frac{1}{3}\int_0^\infty r^{-5/2}(1+r\Lambda)e^{-r\Lambda}
              \bigl(P(\chi u)\bigr)_{3/2}(r)\dd r.
\end{equation}
Here \((P(\chi u))_{3/2}\) denotes the Fourier coefficient
at frequency \(3/2\), defined in \eqref{eq:angular-coefficient}.
The integral converges absolutely in \(H^{s-3/2}(\Sigma)\), since
\(r^{-5/2}(P(\chi u))_{3/2}\in L^2_rH^{s-3/2}\) has bounded
radial support and \((1+r\Lambda)e^{-r\Lambda}\) is uniformly bounded
on \(H^{s-3/2}(\Sigma)\).

The boundary calculation in Subsection~\ref{sec:weak-graph} with
\(\nu=\tfrac32\) gives cutoff independence and the factor
\(-2\nu=-3\). Thus \eqref{eq:B-trace} recovers \(b\) for a
polyhomogeneous \(u\in\ker A\) with smooth leading term
\(\operatorname{Re}(bz^{3/2})\).

\begin{theorem}\label{thm:coefficient-traces}
The coefficient map \(B:\ker A\to H^{s-1}(\Sigma;N^{-\frac32})\)
is bounded and independent of the choice of \(\chi\).
The extension \(R_B\) defined in \eqref{eq:smoothed-B-extension} is a bounded
right inverse of \(B\).
We have the topological direct-sum decomposition
\[
 \ker A
 =R_BH^{s-1}(\Sigma;N^{-\frac32})\oplus r^3\Hmix{2}{s-3/2}(\mathcal I),
\]
with
\begin{equation}\label{eq:state-graph-equivalence}
 \|u\|_{\mathcal D_s}
 \asymp\|B(u)\|_{H^{s-1}(\Sigma)}+\|u-R_B(B(u))\|_{r^3\Hmix{2}{s-3/2}}.
\end{equation}
\end{theorem}

\begin{proof}
For \(u\in\ker A\), apply \eqref{eq:trace-integral} to
\eqref{eq:B-trace} with \(p=0\) and \(\rho(t)=(1+t)e^{-t}\).
Since \(\|\rho\|_{L^2(0,\infty)}^2=5/4\), this gives
\[
 \|B(u)\|_{H^{s-1}(\Sigma)}
 \lesssim\bigl\|r^{-5/2}(P(\chi u))_{3/2}\bigr\|_{L^2_rH^{s-3/2}}
 \lesssim\|u\|_{\mathcal D_s}.
\]
The boundary identity gives \(B=0\) on sections supported away
from \(\Sigma\), hence on \(r^3\Hmix{2}{s-3/2}\) by continuity and
density. Conversely, if \(B(u)=0\), Proposition~\ref{prop:model-weighted-estimates}\textup{(ii)}
in Appendix~\ref{sec:model-bessel} applied to \(\chi u\), followed by
the rescaled elliptic and commutator estimates of
Theorem~\ref{lem:weak-trace}, gives \(u\in r^3\Hmix{2}{s-3/2}\)
with the corresponding norm bound.

The extension \(R_B\) maps boundedly into \(\ker A\): Lemma~\ref{lem:spectral-multipliers}\textup{(ii)} and
\(r^2\Delta_{g_0}-P\in r\operatorname{Diff}_{\mathrm e}^2\) give
\(\|R_Bb\|_{\mathcal D_s}\lesssim\|b\|_{H^{s-1}(\Sigma)}\)
and \(R_Bb\in r^2\Hmix{2}{s-3/2}(\mathcal I)\), so
\(A(R_Bb)=0\) by Theorem~\ref{lem:weak-trace}.
For a finite spectral sum \(b\), \(S_r(b)=b\) near zero, so
\(B(R_Bb)=b\). As for \(R_A\), boundedness and density extend this
identity to all of \(H^{s-1}(\Sigma)\), giving the decomposition
and \eqref{eq:state-graph-equivalence}.
\end{proof}
\section{Deformation theory and regularity}\label{sec:smoothing-transport}

\subsection{Smoothed extension of the deformation}

We construct an extension \(\Phi_{g,v}\) of the normal graph map
\(y\mapsto\exp_y(v):\Sigma\to\Sigma_v\).
In addition to tangential smoothing, our extension is designed to preserve
the normal structure in Donaldson's sense
\cite[Definition~3.1 and Proposition~4.2]{Donaldson}, so as to cancel
the leading singular term arising from the normal Hessian of
\(\operatorname{Re}(z^{3/2})\).

Let \(g\) be a Riemannian metric close to \(g_0\) in
\(\mathcal C^m(M;\operatorname{Sym}^2T^*M)\), with \(m\) chosen
sufficiently large for the fixed Sobolev order \(s\).
Let \(w\in\mathcal C^1(\Sigma;N)\) be sufficiently small, and let
\(N_y(\Sigma_w)\) denote the \(g\)-normal space to \(\Sigma_w\)
at \(\exp_y(w)\). Parallel transport with respect to \(g\) along
the \(g_0\)-geodesic \(t\mapsto\exp_y(tw)\), \(0\leq t\leq1\),
followed by \(g\)-orthogonal projection onto \(N_y(\Sigma_w)\),
defines a linear isomorphism from \(N_y\Sigma\) to \(N_y(\Sigma_w)\).
Let \(\mathcal N_{g,w}(y)\) be its isometric factor in the polar
decomposition, taken with respect to \(g_0\) on \(N_y\Sigma\)
and \(g\) on \(N_y(\Sigma_w)\). Thus
\begin{equation}
 g\bigl(\mathcal N_{g,w}\xi,\mathcal N_{g,w}\zeta\bigr)
 =g_0(\xi,\zeta),\qquad \xi,\zeta\in N_y\Sigma.
\end{equation}

For small \(v\in H^s(\Sigma;N)\) and \(r=|z|>0\), we apply the preceding
identification with \(w=S_r(v)\), where \(S_r\) is defined in
Definition~\ref{def:smooth-extension}, and set
\begin{equation}\label{eq:inner-Fermi-map}
 F_{g,v}(y,z)=\exp_{\Sigma_{S_r(v)}}^g\bigl(\mathcal N_{g,S_r(v)}z\bigr).
\end{equation}
With the radial cutoff \(\chi\) from Section~\ref{sec:setup}, equal to
one for \(r\leq\varepsilon\) and zero for \(r\geq2\varepsilon\), define
in the fixed \(g_0\)-tubular coordinates \(x=(y,z)\) on
\(U_\Sigma\)
\begin{equation}\label{eq:global-deformation}
 \Phi_{g,v}(x)=\exp_x\!\Bigl(\chi(r)\exp_x^{-1}\bigl(F_{g,v}(x)\bigr)\Bigr).
\end{equation}
On \(\Sigma\), set
\(\Phi_{g,v}(y)=\exp_y(v)\), and set \(\Phi_{g,v}=\mathrm{id}\)
for \(r\geq r_0\).

In fixed local coordinates \((y,r,\theta)\) near \(\Sigma\),
we define the local norms as follows:
\begin{align}
 \|f\|_{\mathcal M_s^\infty,\mathrm{loc}}
 &=\sum_{j+\ell\leq s+3/2}
   \|(r\partial_r)^j\partial_\theta^\ell f
       \|_{L^\infty_rL^\infty_\theta H^{s-3/2}},
\\
 \|f\|_{\mathcal M_s^2,\mathrm{loc}}
 &=\sum_{j+\ell\leq s+3/2}
   \|(r\partial_r)^j\partial_\theta^\ell f
       \|_{L^2_rL^\infty_\theta H^{s-3/2}}.
\end{align}
Here \(L^\infty_r\) and \(L^\infty_\theta\) take the essential supremum
of the inner norm in \(r\in(0,\varepsilon)\) and \(\theta\), respectively;
\(L^2_r\) uses the measure \(\dd r\).

For \(p\in\{\infty,2\}\), define
\[
 \|f\|_{\mathcal M_s^p}
 =\bigl\|f|_{\{0<r<\varepsilon\}}\bigr\|_{\mathcal M_s^p,\mathrm{loc}}
  +\|f\|_{H^{s+100}(M\setminus\{r<\varepsilon/2\})}.
\]
The corresponding spaces \(\mathcal M_s^\infty,\mathcal M_s^2\) are Banach
spaces.
The two terms in this norm control the behavior near and away
from \(\Sigma\), respectively. Near \(\Sigma\), applying
\((r\partial_r)^j\) to \(\psi(r\Lambda)\) replaces \(\psi(t)\)
by \((t\partial_t)^j\psi(t)\), without introducing an additional
power of the tangential frequency. Away from \(\Sigma\), the \(H^{s+100}\)
term provides ordinary Sobolev control, where
the required estimates are standard.

Since \(s-3/2>d/2\), H\"older's inequality in \(r\), Sobolev
multiplication on \(\Sigma\), and the Leibniz rule give
\begin{equation}\label{eq:coefficient-product-estimates}
 \|fg\|_{\mathcal M_s^\infty}\leq C\|f\|_{\mathcal M_s^\infty}\|g\|_{\mathcal M_s^\infty},
 \qquad
 \|fg\|_{\mathcal M_s^2}\leq C\|f\|_{\mathcal M_s^\infty}\|g\|_{\mathcal M_s^2},
 \qquad \|f\|_{\mathcal M_s^2}\leq C\|f\|_{\mathcal M_s^\infty}.
\end{equation}
The last inclusion uses the fact that the interval \((0,\varepsilon)\)
has finite length.

Let \(F\) be a smooth finite-dimensional map, and suppose that
\(f\in\mathcal M_s^\infty\) takes values in a compact subset of the
domain of \(F\). Then pointwise composition with \(F\) defines a
\(\mathcal C^\infty\) map from a neighborhood of \(f\) in
\(\mathcal M_s^\infty\) to \(\mathcal M_s^\infty\).
This follows from \eqref{eq:coefficient-product-estimates} and
standard Sobolev composition estimates.
In particular, matrix inversion and the positive square root are
\(\mathcal C^\infty\) on uniformly positive-definite matrix-valued
functions.

\begin{samepage}
\begin{lemma}\label{lem:smoothing-estimates}
As functions of \(v\), the following expressions define bounded linear maps
from \(H^s(\Sigma;N)\) into the indicated spaces:
\begin{equation}
 S_r(v),\ \nabla S_r(v),\ r\nabla^2S_r(v)\in\mathcal M_s^\infty,
 \qquad
 \nabla^2S_r(v),\ r\nabla^3S_r(v)\in\mathcal M_s^2.
\end{equation}
Here \(\nabla^k\) denotes covariant derivatives of order \(k\)
in all spatial directions; tangential derivatives are denoted
by \(\nabla_y\). For \(b\in H^{s-1}(\Sigma;N^{-3/2})\), we also have
\[
 \|S_r(b)\|_{\mathcal M_s^\infty}
 +\|r\nabla S_r(b)\|_{\mathcal M_s^\infty}
 +\|\nabla S_r(b)\|_{\mathcal M_s^2}
 +\|r\nabla^2S_r(b)\|_{\mathcal M_s^2}
 \leq C\|b\|_{H^{s-1}(\Sigma)}.
\]
\end{lemma}
\end{samepage}

\begin{proof}
The bound for \(S_r(v)\) follows from \eqref{eq:profile-sup} with \(p=0\).
For the higher derivatives, we prove
\[
\begin{aligned}
 \|r^{k-1}\nabla^kS_r(v)\|_{\mathcal M_s^\infty}
 &\leq C_k\|v\|_{H^{s-1/2}(\Sigma)}, &&k=1,2,\\
 \|r^{k-2}\nabla^kS_r(v)\|_{\mathcal M_s^2}
 &\leq C_k\|v\|_{H^s(\Sigma)}, &&k=2,3.
\end{aligned}
\]
In local coordinates, each coordinate derivative of order \(k\)
of \(S_r(v)\) is a finite sum of terms
\[
 c(\theta)r^{-a}(r\partial_r)^i\partial_y^\beta S_r(v),
 \qquad a+|\beta|=k,
\]
where \(c\) is smooth, \(i=0\) when \(a=0\), and
\(1\leq i\leq a\) otherwise.
Apply \eqref{eq:profile-sup} and \eqref{eq:profile} at Sobolev order
\(s-3/2+|\beta|\), with \(p=|\beta|-1\) and \(p=|\beta|-2\),
respectively. The resulting input orders are \(s-1/2\) and \(s\).
Negative values of \(p\) occur only when \(i\geq1\), so both
applications are allowed. The radial and angular derivatives in
the coefficient norms preserve the powers of \(r\) and, when
\(p<0\), retain at least one \(r\partial_r\). Covariant derivatives
also contain smooth lower-order terms, which satisfy the same
bounds by \eqref{eq:coefficient-product-estimates}.

For \(b\in H^{s-1}(\Sigma;N^{-3/2})\), the same coordinate
decomposition with \(k=1,2\), \(p=|\beta|-1\), and tangential Sobolev
order \(s-3/2+|\beta|\) gives the bounds for
\(\nabla S_r(b)\) and \(r\nabla^2S_r(b)\) in \(\mathcal M_s^2\).
For \(S_r(b)\) and \(r\nabla S_r(b)\) in \(\mathcal M_s^\infty\),
use \eqref{eq:profile-sup} with \(p=|\beta|\) in the same decomposition
for \(k=0,1\).
The exterior \(H^{s+100}\) bounds follow because \(S_r\) is
uniformly smoothing for \(r\geq\varepsilon/2\) and vanishes
for \(r\geq\varepsilon\).
\end{proof}

\begin{corollary}\label{lem:extensions-transport}
Suppose \(g\) and \(v\) are in fixed small neighborhoods of
\(g_0\) in \(\mathcal{C}^m\) and of zero in \(H^s(\Sigma)\), respectively.
For \(m\) sufficiently large, the map \(\Phi_{g,v}\) is a global \(\mathcal{C}^1\)
diffeomorphism of \(M\), equal to the identity when \(r>2\varepsilon\).
It satisfies
\begin{equation}
 \Phi_{g,v}(y)=\exp_y(v),\qquad
 \Phi_{g,v}(\Sigma)=\Sigma_v,\qquad \Phi_{g_0,0}=\mathrm{id}.
\end{equation}
For smooth \(g,v\), both \(\Phi_{g,v}\) and its inverse are smooth.
\end{corollary}

\begin{proof}
Lemma~\ref{lem:smoothing-estimates} and Sobolev
embedding give uniformly as \(r\downarrow0\)
\[
 {S_r(v)}\to v,\quad\nabla_y {S_r(v)}\to\nabla_y v,\quad
 \partial_r {S_r(v)}\to0,\quad r\nabla_y^2{S_r(v)}\to0,\quad
 r\nabla_y \partial_r {S_r(v)}\to0.
\]
Thus \(\Phi_{g,v}\) extends as a \(\mathcal{C}^1\) map across \(\Sigma\).
The stated identities follow from the construction. Moreover,
\(\Phi_{g,v}\to\mathrm{id}\) in \(\mathcal C^1(M)\) as
\((g,v)\to(g_0,0)\); since \(M\) is compact, this implies that
\(\Phi_{g,v}\) is a global diffeomorphism for sufficiently small data.
For smooth \(g,v\), the infinite-order vanishing of
\(S_r(v)-v\) from Corollary~\ref{cor:smoothing-flatness} gives
smoothness of \(\Phi_{g,v}\) and its inverse.

\end{proof}

We study the Laplacian associated with the pulled-back metric \(\Phi_{g,v}^*g\).
In local coordinates \((y,z)\), write
\[
 \Delta_{\Phi_{g,v}^*g}
 =a_{g,v}^{ij}\partial_i\partial_j+c_{g,v}^i\partial_i,
\]
where \(a_{g,v}=(a_{g,v}^{ij})\) is the inverse matrix of the
pulled-back metric \(\Phi_{g,v}^*g\), and
\(c_{g,v}=(c_{g,v}^i)\) collects the first-order coefficients.

Let \(a_{g,v}^N\) denote the matrix of normal--normal coefficients of
\(a_{g,v}\) in the coordinates \((z_1,z_2)\).
Applying \(\Delta_{\Phi_{g,v}^*g}\) to the leading term
\(\operatorname{Re}(S_r(b)z^{3/2})\) produces the singular term
\(\operatorname{Re}(a_{g,v}^{\alpha\beta}S_r(b)
\partial_{z_\alpha}\partial_{z_\beta}z^{3/2})\).
If \(a_{g,v}^N=I\), this singular term vanishes because
\((\partial_{z_1}^2+\partial_{z_2}^2)z^{3/2}=0\).

\begin{remark}
The following example illustrates why tangential smoothing alone is insufficient.
In the flat product model, choose a smooth real displacement \(v(t)\)
that is affine with \(v'\ne0\) on a coordinate patch.
The uncorrected translation \(\Phi(t,z_1,z_2)=(t,z_1+v(t),z_2)\)
gives \(a^N=\operatorname{diag}(1+(v')^2,1)\) and, with \(z=z_1+iz_2\),
\[
 \Delta_{\Phi^*g_0}\operatorname{Re}(z^{3/2})
 =\tfrac34(v')^2\operatorname{Re}(z^{-1/2})\notin rL^2.
\]
This quadratic singular term clearly persists when \(v\)
is replaced by \(S_r(v)\).
\end{remark}

Besides controlling the coefficients \(a_{g,v}\) and \(c_{g,v}\),
we need extra control of \(\chi(r)(a_{g,v}^N-I)/r\),
where \(\chi\) is the radial cutoff from \eqref{eq:global-deformation}.

\begin{proposition}\label{prop:pullback-coefficients}
For \(m\) sufficiently large, there are small open
neighborhoods of \(g_0\) in \(\mathcal{C}^m\) and of zero in
\(H^s(\Sigma;N)\) on which
\[
 a_{g,v}\in\mathcal M_s^\infty,\qquad
 \chi(r)\frac{a_{g,v}^N-I}{r},\,c_{g,v}\in\mathcal M_s^2.
\]
All three expressions define \(\mathcal C^1\) maps of \((g,v)\)
into the indicated spaces.
\end{proposition}

\begin{proof}
Throughout this proof, we suppress the subscripts \((g,v)\).
Uniform smoothing on \(M\setminus\{r<\varepsilon/2\}\) and standard
composition estimates give the exterior \(H^{s+100}\) bounds and
\(\mathcal C^1\) parameter dependence for sufficiently large \(m\).
We therefore work on \(\{0<r<\varepsilon\}\), where \(\chi=1\).

Set \(w=S_r(v)\). Integrating \eqref{eq:inner-Fermi-map} along
the normal segment with \(w\) held fixed gives, in local coordinates,
\[
 \Phi(y,z)=\exp_y(w)+\sum_{\alpha=1}^2 z_\alpha
 \int_0^1\left.\partial_{\zeta_\alpha}
 \bigl[\exp_{\Sigma_w}^g(\mathcal N_{g,w}\zeta)\bigr]
 \right|_{\zeta=tz}\dd t .
\]
The integrals depend on \(y,z,w,\nabla_yw\). By parameter dependence
of geodesics and parallel transport, Lemma~\ref{lem:smoothing-estimates}
and Sobolev composition, these integrals and \(\exp_y(w)\), together
with their first two derivatives in the indicated arguments, depend
\(\mathcal C^1\) on \((g,v)\) in \(\mathcal M_s^\infty\).

Only the integrals involve \(\nabla_yw\), so in \(\partial\Phi\)
every second derivative of \(w\) carries a factor of \(r\).
In \(\partial^2\Phi\), the terms containing second or third derivatives
of \(w\) are \(\mathcal M_s^\infty\)-multiples of
\[
 \nabla^2 w,\qquad r\nabla^3 w,\qquad
 (r\nabla^2 w)\nabla^2 w .
\]
Here \(z_\alpha/r\) is a smooth angular factor.
Since \(r\nabla^2 w\in\mathcal M_s^\infty\), Lemma~\ref{lem:smoothing-estimates}
and \eqref{eq:coefficient-product-estimates} give
\begin{equation}\label{eq:christoffel}
 \partial\Phi\in\mathcal M_s^\infty,\qquad
 \partial^2\Phi\in\mathcal M_s^2,
\end{equation}
with \(\mathcal C^1\) dependence on \((g,v)\).
Composition with \(\Phi\) puts \(g_{ij}\) and their first derivatives
in \(\mathcal M_s^\infty\) with the same parameter dependence.
Smooth inversion therefore gives
\(a=((\partial\Phi)^t(g_{ij}\circ\Phi)\partial\Phi)^{-1}
\in\mathcal M_s^\infty\).
Both \(c\) and \(\partial_r a^N\) are affine in \(\partial^2\Phi\)
with \(\mathcal M_s^\infty\) coefficients. Thus \(c,\partial_r a^N\in
 \mathcal M_s^2\) with \(\mathcal C^1\) dependence.

By the limits in the proof of Corollary~\ref{lem:extensions-transport},
the tangential columns of \(d\Phi\) along \(\Sigma\) span \(T\Sigma_v\),
and the normal columns form the \(g\)-orthonormal normal frame
given by \(\mathcal N_{g,v}\). Hence \(a^N(0)=I\).
Continuity at \(r=0\) and radial integrability of \(\partial_r a^N\)
give
\begin{equation}\label{eq:normal-hardy}
 \frac{a^N(r)-I}{r}=\int_0^1(\partial_r a^N)(rt)\dd t .
\end{equation}
The averaging operator commutes with \(r\partial_r\) and \(\partial_\theta\).
By Minkowski's inequality and dilation in \(L^2(\dd r)\), its norm on
\(\mathcal M_s^2\) over \(0<r<\varepsilon\) is at most
\(\int_0^1t^{-1/2}\dd t=2\).
Both assertions follow by first integrating over \([\eta,1]\)
and then letting \(\eta\downarrow0\). This bounded linear operator
preserves \(\mathcal C^1\) dependence, so multiplication by \(\chi\)
and the exterior estimates give the remaining assertion.
\end{proof}

\begin{proposition}\label{prop:pullback-laplacian}
Let \(L=a^{ij}\partial_i\partial_j+c^i\partial_i\) be a second-order
differential operator on \(\mathcal I\), written in the fixed local
coordinates and flat trivializations, with symmetric principal
coefficients \(a^{ij}\). Let \(a^N\) denote its matrix of normal--normal
coefficients. Suppose that
\[
 a\in\mathcal M_s^\infty,\qquad
 \frac{\chi(r)(a^N-I)}r,\,c\in\mathcal M_s^2.
\]
Then \(L\) defines a bounded linear map
\[
 L:\ker A\longrightarrow r\Hmix{0}{s-3/2}(\mathcal I),
\]
satisfying
\[
 \|Lu\|_{r\Hmix{0}{s-3/2}}
 \leq C\!\left(\|a\|_{\mathcal M_s^\infty}
       +\left\|\frac{\chi(r)(a^N-I)}r\right\|_{\mathcal M_s^2}
       +\|c\|_{\mathcal M_s^2}\right)
       \|u\|_{\mathcal D_s}.
\]
Moreover, \(\mathcal C^1\) dependence of the three coefficient expressions
on parameters in the indicated spaces implies \(\mathcal C^1\) dependence
of \(L|_{\ker A}\) in operator norm.
\end{proposition}

\begin{proof}
For \(u\in\ker A\), Theorem~\ref{thm:coefficient-traces}
gives \(u=R_Bb+w\), where
\(R_Bb=\operatorname{Re}(S_r(b)z^{3/2})\) and
\[
 \|b\|_{H^{s-1}(\Sigma)}
 +\|w\|_{r^3\Hmix{2}{s-3/2}}
 \leq C\|u\|_{\mathcal D_s}.
\]

For the remainder \(w\), \(r^{-1}Lw\) involves \(a\) and \(rc\)
multiplying edge derivatives of \(r^{-3}w\) of order at most two
and one, respectively. Set \(k=s-3/2\) and
\(D=(r\partial_r)^j\partial_\theta^\ell\), \(j+\ell\le k\).
On \(0<r<\varepsilon\), apply one-dimensional Sobolev embedding
in \(x=\log r\) to \(r^{1/2}Dc\) at each \(\theta\).
Since \(\dd x=\dd r/r\) and \(j+\ell+1\le k+1\), taking the
supremum in \(\theta\) gives
\[
 \|r^{1/2}Dc\|_{L^\infty_rL^\infty_\theta H^k}
 \lesssim \|Dc\|_{L^2_rL^\infty_\theta H^k}
     +\|r\partial_rDc\|_{L^2_rL^\infty_\theta H^k}
 \lesssim \|c\|_{\mathcal M_s^2}.
\]
This controls \(D(rc)=r(r\partial_r+1)^j\partial_\theta^\ell c\)
in \(L^\infty_rL^\infty_\theta H^k\). Multiplication
\(H^k\times H^t\to H^t\) in \(y\) for \(0\le t\le k\), the Leibniz
rule and the exterior estimates now give
\[
 \|Lw\|_{r\Hmix{0}{k}}
 \leq C\bigl(\|a\|_{\mathcal M_s^\infty}+\|c\|_{\mathcal M_s^2}\bigr)
        \|w\|_{r^3\Hmix{2}{k}}.
\]

Since the reference volume form is comparable to \(r\dd r\dd\theta\dd V_\Sigma\)
and \(\mathcal M_s^2\) controls the required \(\mathrm b\)-derivatives,
\[
 \|LR_Bb\|_{r\Hmix{0}{s-3/2}}
 \leq C\bigl\|r^{-1/2}LR_Bb\bigr\|_{\mathcal M_s^2}.
\]
We use the bounds for \(S_r(b)\) and its first two spatial derivatives
in Lemma~\ref{lem:smoothing-estimates}.
Here \(\partial\) denotes coordinate derivatives, which satisfy the same estimates
as the covariant derivatives since their difference contributes only lower-order terms.

The indices \(\alpha,\beta\) refer to the normal coordinates
\(z_1,z_2\), while \(i,j\) range over all coordinates.
The Leibniz rule gives
\[
\begin{aligned}
 LR_Bb
 =\operatorname{Re}\Bigl(
 &a^{\alpha\beta}S_r(b)
       \partial_{z_\alpha}\partial_{z_\beta}z^{3/2}
 +2a^{i\beta}(\partial_i S_r(b))
       \partial_{z_\beta}z^{3/2}\\
 &+a^{ij}(\partial_i\partial_j S_r(b))z^{3/2}
 +c^\beta S_r(b)\partial_{z_\beta}z^{3/2}
 +c^i(\partial_i S_r(b))z^{3/2}
 \Bigr).
\end{aligned}
\]
Since \((\partial_{z_1}^2+\partial_{z_2}^2)z^{3/2}=0\),
only \(a^N-I\) contributes to the first term.
We have
\[
 \frac{\chi(r)(a^N-I)}r\,S_r(b),\quad
 a\,\partial S_r(b),\quad a(r\partial^2 S_r(b)),\quad
 c\,S_r(b),\quad c\bigl(r\partial S_r(b)\bigr)\ \in\mathcal M_s^2.
\]
Indeed, each is a product of an \(\mathcal M_s^\infty\) factor and
an \(\mathcal M_s^2\) factor, so
\eqref{eq:coefficient-product-estimates} yields
\[
 \|LR_Bb\|_{r\Hmix{0}{s-3/2}}
 \leq C\!\left(\|a\|_{\mathcal M_s^\infty}
       +\left\|\frac{\chi(r)(a^N-I)}r\right\|_{\mathcal M_s^2}
       +\|c\|_{\mathcal M_s^2}\right)
       \|b\|_{H^{s-1}(\Sigma)}.
\]
Together with the remainder estimate, this proves the stated bound.
Applying the same estimates to coefficient differences gives bounded
linear dependence on those differences in operator norm, and hence
the asserted \(\mathcal C^1\) parameter dependence.
\end{proof}

Together with Proposition~\ref{prop:pullback-coefficients},
this gives the \(\mathcal C^1\) map
\[
 (g,v)\longmapsto\Delta_{\Phi_{g,v}^*g}|_{\ker A}
       \in\mathcal L(\ker A,r\Hmix{0}{s-3/2}(\mathcal I)).
\]
Here \(\mathcal L\) denotes the Banach space of bounded linear operators.

\subsection{Proof of Theorem~\ref{thm:analytic-main}}

Recall the background configuration in Theorem~\ref{thm:analytic-main}:
\(g_0\) is the reference metric, and \(\omega_0\) is the nondegenerate
\(g_0\)-harmonic representative of
\(\kappa_0\in H^1(M\setminus\Sigma;\mathcal I)\).
Let \(u_0\) be its potential, so \(du_0=\omega_0\). Its coefficients satisfy
\(A_0=0\), and \(B_0\in\mathcal C^\infty(\Sigma;N^{-3/2})\)
is nowhere vanishing. Globally, \(u_0\) is an affine section,
and we interpret
\(\Delta_{\Phi_{g,v}^*g}u_0=\Div_{\Phi_{g,v}^*g}\omega_0\),
which defines a section on \(M\setminus\Sigma\).

For \(g\) near \(g_0\) and \(\kappa\) near \(\kappa_0\), we seek a
normal graph \(\Sigma_v=\Phi_{g,v}(\Sigma)\) and a \(g\)-harmonic form
on its complement with the transported local system
\((\Phi_{g,v}^{-1})^*\mathcal I\) and period class
\((\Phi_{g,v}^{-1})^*\kappa\).

To vary the period class without changing the expansion near \(\Sigma\),
we choose a smooth closed representative for each element of a basis of
\(H^1(M\setminus\Sigma;\mathcal I)\).
Since \({H^1(\{0<r<2r_0\};\mathcal I)=0}\), each representative has a
potential on the punctured tube. We multiply this potential by a cutoff
supported in \(\{r<2r_0\}\) and equal to one near \(\{r\leq2\varepsilon\}\).
We then subtract the differential of this product from the representative.
This leaves the cohomology class unchanged and makes the form vanish
where the cutoff is one.

Extending this choice linearly gives a representative \(\alpha_\kappa\)
for each class \(\kappa\). Since the basis is finite, all these forms
are supported in a fixed compact set away from the deformation region.
We extend \(\alpha_\kappa\) by zero from the common exterior region to
\(M\setminus\Sigma_v\), keeping the same notation.
Since \(\Phi_{g,v}=\mathrm{id}\) near the support of \(\alpha_\kappa\),
\begin{equation}\label{eq:exterior-source}
 \Phi_{g,v}^*\alpha_\kappa=\alpha_\kappa,\qquad
 \Div_{\Phi_{g,v}^*g}\alpha_\kappa=\Div_g\alpha_\kappa.
\end{equation}

Since \(\omega_0\) and \(\alpha_{\kappa_0}\) represent the same cohomology class, there is
a global \(\mathcal I\)-valued section \(p_0\) with
\(dp_0=\omega_0-\alpha_{\kappa_0}\). On the collar, \(\alpha_{\kappa_0}=0\),
so \(p_0=u_0\).

The unknowns are \(e=(v,h)\in H^s(\Sigma;N)\oplus\ker A\),
equipped with the product norm
\[
 \|(v,h)\|_{H^s(\Sigma;N)\oplus\ker A}
 =\|v\|_{H^s(\Sigma)}+\|h\|_{\mathcal D_s},
\]
where \(v\) determines the branch set and
\(h\in\ker A=\{h\in\mathcal D_s:A(h)=0\}\) corrects the
potential. For fixed \(\kappa\), the closed form
\begin{equation}
 \omega_e=\omega_0+dh+\alpha_{\kappa-\kappa_0}
 =d(p_0+h)+\alpha_\kappa
\end{equation}
represents \(\kappa\) on \(M\setminus\Sigma\).
Its transport \((\Phi_{g,v}^{-1})^*\omega_e\) is closed and represents
\((\Phi_{g,v}^{-1})^*\kappa\) on \(M\setminus\Sigma_v\).
It is \(g\)-coclosed precisely when \(\omega_e\) is coclosed for
\(\Phi_{g,v}^*g\). By \eqref{eq:exterior-source}, this is the equation
\begin{equation}\label{eq:nonlinear-residual}
 \mathcal F(g,\kappa;e)
 \coloneqq\Div_{\Phi_{g,v}^*g}\omega_e
 =\Delta_{\Phi_{g,v}^*g}(p_0+h)+\Div_g\alpha_\kappa=0.
\end{equation}
On the collar where \(\alpha_{\kappa-\kappa_0}=0\), we have
\(\omega_e=d(u_0+h)\). Since \(A_0=0\) and \(A(h)=0\), the
\(z^{1/2}\) coefficient of \(u_0+h\) vanishes there.
Moreover, \(B_0+B(h)\) remains nowhere vanishing for small \(h\)
by Theorem~\ref{thm:coefficient-traces} and the Sobolev embedding
\(H^{s-1}(\Sigma)\hookrightarrow C^0(\Sigma)\).

\begin{lemma}\label{lem:residual-C1}
For \(m\) sufficiently large, the residual map \(\mathcal F\) is
\(\mathcal C^1\) from a neighborhood of \((g_0,\kappa_0;0)\) in
\[
 \mathcal C^m(M;\operatorname{Sym}^2T^*M)
 \times H^1(M\setminus\Sigma;\mathcal I)
 \times\bigl(H^s(\Sigma;N)\oplus\ker A\bigr)
\]
to \(rH_{\mathrm e,\mathrm b}^{0,s-3/2}(\mathcal I)\), and
\(\mathcal F(g_0,\kappa_0;0)=0\).
\end{lemma}

\begin{proof}
As \(A_0=0\) and \(p_0=u_0\) near \(\Sigma\),
Remark~\ref{rem:related-regularity} (\(N=0\)) and
Corollary~\ref{cor:smoothing-flatness} give
\begin{equation}\label{eq:background-graph}
 p_0-R_BB_0\in r^3H_{\mathrm b}^\infty(\mathcal I).
\end{equation}
Thus \(p_0\in\ker A\) and \(B(p_0)=B_0\) by Theorem~\ref{thm:coefficient-traces}.
In \eqref{eq:nonlinear-residual}, the Laplacian term is \(\mathcal C^1\)
by Propositions~\ref{prop:pullback-coefficients} and~\ref{prop:pullback-laplacian}
and bounded bilinear evaluation. The term \(\Div_g\alpha_\kappa\) is
\(\mathcal C^1\) by the exterior estimates, since \(\alpha_\kappa\) is smooth,
depends linearly on \(\kappa\), and has fixed compact support away from \(\Sigma\).
Finally, \(\mathcal F(g_0,\kappa_0;0)=\Div_{g_0}\omega_0=0\).
\end{proof}

\begin{remark}
In the flat product model \(u_0=\operatorname{Re}(z^{3/2})\),
the ordinary extension \(\chi(r)v\) gives the linearized residual at \(v=0\)
\[
 \nu\longmapsto-\tfrac32(\Delta_y\nu)\operatorname{Re}(z^{1/2})
\]
on \(\{0<r<\varepsilon\}\), for a smooth real normal variation \(\nu\).
Its \(r\Hmix{0}{s-3/2}\) norm requires
\(\Delta_y\nu\in H^{s-3/2}(\Sigma)\), hence
\(\nu\in H^{s+1/2}(\Sigma)\): a loss of half a derivative
relative to \(H^s(\Sigma)\).
This toy model illustrates the need for tangential smoothing.
\end{remark}

\begin{proposition}\label{lem:state-linearization}
The state derivative \(D_e\mathcal F(g_0,\kappa_0;0)\)
is a bounded isomorphism from \(H^s(\Sigma;N)\oplus\ker A\) onto
\(rH_{\mathrm e,\mathrm b}^{0,s-3/2}(\mathcal I)\).
\end{proposition}

\begin{proof}
For \(\nu\in H^s(\Sigma;N)\), set
\[
 T\nu\coloneqq-(\Delta_{g_0}|_{\mathcal D_s})^{-1}
       \bigl(D_v\mathcal F(g_0,\kappa_0;0)[\nu]\bigr).
\]
By Proposition~\ref{prop:central} and Lemma~\ref{lem:residual-C1},
\(T:H^s(\Sigma;N)\to\mathcal D_s\) is bounded linear, and
\begin{equation}
 D_e\mathcal F(g_0,\kappa_0;0)(v,h)
   =\Delta_{g_0}(h-Tv).
\end{equation}

For smooth \(\nu\), use the same symbol for the velocity field
\(\left.\frac{\mathrm d}{\mathrm dt}\right|_{t=0}\Phi_{g_0,t\nu}\),
a smooth extension of \(\nu\) by \eqref{eq:inner-Fermi-map} and
Corollary~\ref{cor:smoothing-flatness}. On a small coordinate ball
compactly contained in \(M\setminus\Sigma\), write \(\omega_0=du\)
in a flat trivialization. On any smaller concentric ball, for
sufficiently small \(|t|\), we have
\[
 \mathcal F(g_0,\kappa_0;t\nu,0)=\Delta_{\Phi_{g_0,t\nu}^*g_0}u,
 \qquad
 \Delta_{\Phi_{g_0,t\nu}^*g_0}(\Phi_{g_0,t\nu}^*u)=0 .
\]
Differentiating at \(t=0\) and identifying the derivative in
\(L^2_{\mathrm{loc}}\) by Lemma~\ref{lem:residual-C1} gives
\begin{equation}\label{eq:material-sign}
 D_v\mathcal F(g_0,\kappa_0;0)[\nu]
 =-\Delta_{g_0}\bigl(\omega_0(\nu)\bigr).
\end{equation}
On the collar, \(\omega_0=dp_0\). Differentiating \eqref{eq:background-graph}
along the smooth extension of \(\nu\), we obtain by
Corollary~\ref{cor:smoothing-flatness}
\[
 \omega_0(\nu)-R_A\bigl(\tfrac32 B_0\nu\bigr)
 \in r^2H_{\mathrm b}^\infty(\mathcal I).
\]
Indeed, tangential derivatives preserve the weight, while a normal
derivative costs one power of \(r\). The normal component of the
extension is \(\nu(y)+O(r)\). Theorem~\ref{lem:weak-trace} thus gives
\(\omega_0(\nu)\in\mathcal E_s\). By \eqref{eq:material-sign} and
Lemma~\ref{lem:residual-C1}, we have \(\omega_0(\nu)\in\mathcal D_s\).
Uniqueness in Proposition~\ref{prop:central} yields \(T\nu=\omega_0(\nu)\).
Thus \(A(T\nu)=\tfrac32B_0\nu\), with the natural pairing
\(N^{-\frac32}\otimes N\to N^{-\frac12}\);
the identity extends to all \(\nu\in H^s(\Sigma;N)\) by continuity.

For \(f\in r\Hmix{0}{s-3/2}(\mathcal I)\), set
\[
 u=(\Delta_{g_0}|_{\mathcal D_s})^{-1}f.
\]
The linearization formula and \(A(Tv)=\tfrac32B_0v\) show that
the linearized equation with \(h\in\ker A\) is equivalent to
\[
 h-Tv=u,\qquad A(u)+\tfrac32B_0v=0.
\]
Since \(B_0\) is nowhere vanishing, the unique solution is
\begin{equation}
 v=-\tfrac23B_0^{-1}A(u),\qquad h=u+Tv.
\end{equation}
Propositions~\ref{prop:central} and~\ref{prop:strong-A}, boundedness
of \(T\), and smoothness of \(B_0^{-1}\) give
\[
 \|v\|_{H^s(\Sigma)}+\|h\|_{\mathcal D_s}
 \leq C\|u\|_{\mathcal D_s}
 \leq C\|f\|_{r\Hmix{0}{s-3/2}},
\]
so the inverse is bounded.
\end{proof}

\begin{proof}[Proof of Theorem~\ref{thm:analytic-main}]
By Lemma~\ref{lem:residual-C1} and Proposition~\ref{lem:state-linearization},
the Banach implicit function theorem gives the asserted locally unique
\(\mathcal C^1\) solution map, satisfying
\begin{equation}
 \mathcal F(g,\kappa;e(g,\kappa))=0.
\end{equation}

To verify \textup{(ii)} at this finite order, write
\(p_0+h=R_Bb+w\), with \(b=B_0+B(h)\), by
\eqref{eq:background-graph} and Theorem~\ref{thm:coefficient-traces}.
Since \(r\dd r=r^2\dd(\log r)\), we have \(r^{-2}w\in H^{s-3/2}\)
in the cylindrical variables \((y,\log r,\theta)\) on the angular double cover.
As \(s-3/2>(d+2)/2+2\), Sobolev embedding gives
\(\partial^jw=o(r^{2-j})\) in \((y,z)\) for \(0\le j\le2\).
By the spectral tail estimate in the proof of
Corollary~\ref{cor:smoothing-flatness} and Sobolev embedding,
\[
 \partial^j(S_r(b)-b)=O(r^{3-j})\quad(0\le j\le2),\qquad
 \partial^j(S_r(v)-v)=O(r^{4-j})\quad(0\le j\le3).
\]
Indeed, \(s>d/2+4\) and each normal derivative costs at most \(r^{-1}\).
Thus \(p_0+h=\operatorname{Re}(bz^{3/2})+o(r^2)\) on the collar,
with the corresponding bounds through two derivatives.
Since the normal frame depends only on the first tangential jet of \(S_r(v)\),
\(\Phi_{g,v}\) is a \(\mathcal C^2\) diffeomorphism.
In the chosen frames, \(\Phi_{g,v}\) agrees to first order along the zero
section with the \(g\)-normal coordinate map for \(\Sigma_v\).
The transition map is therefore \(\mathrm{id}+O(r^2)\) and preserves
the leading \(r^{3/2}\) term, so \(A=0\) and \(B=b\) in these coordinates. The transported form and its covariant derivative are therefore
\(O(r^{1/2})\) and \(O(r^{-1/2})\), respectively, in normal distance
to \(\Sigma_v\), and both belong to \(L^2\).

For uniqueness on the fixed graph \(\Sigma_v\), the difference of two
\(L^2\)-harmonic representatives of the same class pulls back to
\(df\) with \(\Delta_{\Phi_{g,v}^*g}f=0\).
The angular estimate in \eqref{eq:hardy} gives \(f/r\in L^2\).
Multiplying \(f\) by a cutoff vanishing for \(r<\delta\), equal to
one for \(r>2\delta\) and with derivative bounded by \(C/r\), thus
approximates \(f\) in the energy norm as \(\delta\downarrow0\).
Testing the weak equation against these approximants gives \(df=0\).
\end{proof}
\subsection{Proof of Theorem~\ref{thm:regularity}}

We recover tangential derivatives of \(v\) by varying the metric along
flows and using uniqueness at a lower Sobolev order. Fix an integer \(q\) with \(d/2+3<q<s-d/2-5\). Apply
Theorem~\ref{thm:analytic-main} at orders \(s\) and \(q+3/2\) with
the same cutoffs and representatives and \(m\) large enough for both.
By continuous inclusion we can fix the data neighborhoods so that
the order-\(s\) solutions lie in the lower-order uniqueness neighborhood,
where the state derivative is invertible. The two solution maps agree.

At either order, the equation itself controls the size of \(h\).
For \((g,\kappa,v)\) sufficiently close to \((g_0,\kappa_0,0)\),
\((v,0)\) lies in the state neighborhood and
\(D_e\mathcal F(g,\kappa;v,0)\) has a uniformly bounded inverse
by Proposition~\ref{lem:state-linearization} and continuity.
The residual in \eqref{eq:nonlinear-residual} is affine in \(h\).
For every \(h\in\ker A\) we have
\[
 \Delta_{\Phi_{g,v}^*g}(p_0+h)+\Div_g\alpha_\kappa
 =\mathcal F(g,\kappa;v,0)+D_e\mathcal F(g,\kappa;v,0)(0,h).
\]
Thus any solution satisfies
\begin{equation}\label{eq:automatic-smallness}
 (0,h)=-\bigl[D_e\mathcal F(g,\kappa;v,0)\bigr]^{-1}
                \mathcal F(g,\kappa;v,0),
\end{equation}
without any prior smallness assumption on \(h\).
Since \(\mathcal F(g_0,\kappa_0;0)=0\), we may choose \(\mathcal G\)
small enough and then restrict the data neighborhoods at the outset
so that \(v(g,\kappa)\in\mathcal G\) and every solution with
\(v\in\mathcal G\) lies in the uniqueness neighborhood at the
order under consideration.

For a smooth family as in Theorem~\ref{thm:regularity}, the metric
is jointly smooth in the parameters and the spatial variables.
The compositions in the proof of Proposition~\ref{prop:pullback-coefficients}
are therefore smooth in the parameters and in the bounded linear
expressions of Lemma~\ref{lem:smoothing-estimates}. After differentiation,
each product in \eqref{eq:christoffel} still requires at most one
\(\mathcal M_s^2\) factor, with the others in \(\mathcal M_s^\infty\).
The averaging operator in \eqref{eq:normal-hardy} is bounded, linear
and independent of the parameters.
By \eqref{eq:coefficient-product-estimates}, the product and composition
estimates in Proposition~\ref{prop:pullback-laplacian} and
Lemma~\ref{lem:residual-C1} apply after any number of differentiations. Thus \(\mathcal F\)
is jointly smooth in the parameters and the state, and the implicit
function theorem gives smooth dependence at order \(q+3/2\).

Fix smooth data \((g,\kappa)\in\mathcal U\times\mathcal K\) with
solution \((v,h)\).
Set \(p=p_0+h\) and \(G=\Phi_{g,v}^*g\).
By \eqref{eq:nonlinear-residual} and \eqref{eq:background-graph},
\(p\in\ker A\) and \(\Delta_Gp=-\Div_g\alpha_\kappa\).

Take the \(g_0\)-horizontal lifts of finitely many vector fields
spanning \(T\Sigma\). Cut them off radially so that they vanish
near the supports of the representatives and are unchanged on a
collar containing all small graphs. There any finite composition of
their flows has the form \(\varphi_\tau(y,z)=(f_\tau(y),R_\tau(y)z)\),
where \(R_\tau\) is parallel transport. For small \(\tau\), set
\[
 g^\tau=\varphi_\tau^*g,\qquad
 v^\tau=R_\tau^{-1}(v\circ f_\tau),\qquad
 \Psi_\tau=\Phi_{g,v}^{-1}\circ\varphi_\tau\circ\Phi_{g^\tau,v^\tau}.
\]

\begin{lemma}\label{lem:flow-identity}
For sufficiently small \(\tau\), the solution for \((g^\tau,\kappa)\) satisfies
\[
 R_\tau^{-1}(v\circ f_\tau)=v(g^\tau,\kappa).
\]
\end{lemma}

\begin{proof}
Since \(\varphi_\tau(\Sigma_{v^\tau})=\Sigma_v\), \(\Psi_\tau\)
preserves \(\Sigma\). Its flat lift from the identity is trivial near
the supports of the representatives, where \(g^\tau=g\).
Pulling back by \(\Psi_\tau\) gives
\[
 G^\tau=\Psi_\tau^*G=\Phi_{g^\tau,v^\tau}^*g^\tau,\qquad
 \Delta_{G^\tau}(\Psi_\tau^*p)=-\Div_{g^\tau}\alpha_\kappa .
\]

By \eqref{eq:automatic-smallness}, it suffices to verify that
\(\Psi_\tau^*p-p_0\in\ker A\) at order \(q+3/2\).
As in Corollary~\ref{cor:smoothing-flatness}, spectral support in
\(\lambda\gtrsim r^{-1}\) and Sobolev embedding give, for Cartesian
derivatives of order \(j\le q+5\),
\[
 \|\partial^j(S_r(v)-v)\|_{L^\infty_y}
 \lesssim r^{s-a-j}\|v\|_{H^s},\qquad d/2<a<s-q-5 .
\]
Each normal derivative costs \(r^{-1}\). Thus \(v\mapsto S_r(v)\) is
bounded from \(H^s\) to \(\mathcal C^{q+5}\) across \(\Sigma\).
Since \(\mathcal N_{g,w}\) uses only the first jet of \(w\),
\eqref{eq:inner-Fermi-map}--\eqref{eq:global-deformation} show that
\(\Psi_\tau\) is a \(\mathcal C^{q+4}\) diffeomorphism and
\(G^\tau\in\mathcal C^{q+3}\).

Write \(H_{\mathrm b}^j=\Hmix{0}{j}\). By \eqref{eq:weak-kernel},
\(p\in r^2\Hmix{2}{s-3/2}\subset r^2H_{\mathrm b}^{q+2}\).
Since \(\Psi_\tau\) preserves \(\Sigma\), its normal components divided
by \(r\) extend in polar coordinates to a nonvanishing
\(\mathcal C^{q+3}\) vector at \(r=0\). The same holds for the inverse.
Thus \(r\circ\Psi_\tau\asymp r\), and the chain rule in
\((y,\log r,\theta)\) gives
\(\Psi_\tau^*p\in r^2H_{\mathrm b}^{q+2}\subset r^2\Hmix{2}{q}\).

Along \(\Sigma\), the normal columns of \(d\Phi_{g^\tau,v^\tau}\)
form an orthonormal frame perpendicular to the graph.
Hence the normal coefficients of \((G^\tau)^{-1}\) and \(g_0^{-1}\)
agree there. Dividing their difference by \(r\) in polar coordinates
gives
\[
 r^2(\Delta_{g_0}-\Delta_{G^\tau})=rQ_\tau ,
\]
where \(Q_\tau\) has \(\mathrm b\)-order at most two with
\(\mathcal C^q\) coefficients up to \(r=0\). Indeed, all other terms
already carry a factor of \(r\) when written in \(\mathrm b\)-derivatives.
Since the source vanishes near \(\Sigma\),
\[
 r^2\Delta_{g_0}(\Psi_\tau^*p)
 =rQ_\tau(\Psi_\tau^*p)-r^2\Div_{g^\tau}\alpha_\kappa
 \in r^3H_{\mathrm b}^q .
\]
Thus \(\Psi_\tau^*p\in\mathcal D_{q+3/2}\), and
\eqref{eq:weak-kernel} and \eqref{eq:background-graph} give
\(\Psi_\tau^*p-p_0\in\ker A\).
As \(g^\tau\to g\) in \(\mathcal C^m\) and \(v^\tau\to v\) in \(H^s\),
\eqref{eq:automatic-smallness} and lower-order uniqueness identify
\((v^\tau,\Psi_\tau^*p-p_0)\) with the solution for \((g^\tau,\kappa)\).
\end{proof}

By joint continuity, the identity in Lemma~\ref{lem:flow-identity}
holds locally in the flow and data parameters. Its right-hand side
is smooth in these parameters with values in \(H^{q+3/2}\).
For a single field \(X\), we differentiate at \(\tau=0\) in the sense
of distributions. Since \(R_\tau\) is parallel transport, we obtain
\[
 \nabla_Xv=\left.\partial_\tau v(g^\tau,\kappa)\right|_{\tau=0}.
\]
For an ordered composition of flows, we differentiate once in each
flow parameter at zero. This gives the corresponding iterated covariant
derivative of \(v\). Each such derivative therefore depends smoothly
on the data parameters in \(H^{q+3/2}\).

Since the fields span \(T\Sigma\), we obtain \(v\in H^{q+3/2+j}\)
for every \(j\). The norm in this space is equivalent to the sum of
the \(H^{q+3/2}\)-norms of \(v\) and its iterated derivatives through
order \(j\). Thus the linear map taking \(v\) to this list of sections
has closed range and a bounded inverse on its range.
Applying this inverse gives smooth dependence of \(v\) in \(H^{q+3/2+j}\).
The data neighborhoods stay fixed as \(j\) increases.
Only the allowed flow times may shrink.

We now apply elliptic regularity to \(p\). By
Corollaries~\ref{cor:smoothing-flatness} and~\ref{lem:extensions-transport},
\(G\) is smooth, also in families.
Since \(r^2\Delta_G\) is edge elliptic, the proof of
Proposition~\ref{prop:central} applies in the fixed coordinates.
For each \(j\ge0\), smooth inversion of
\(\Delta_G:r\Hmix{2}{j}\to r^{-1}H_{\mathrm b}^j\)
and uniqueness at \(j=0\) show that \(p=-\Delta_G^{-1}\Div_g\alpha_\kappa\)
depends smoothly on the parameters in \(r\Hmix{2}{j}\).

On the collar we have \(r^2\Delta_{g_0}p=rQ_0p\), with \(Q_0\in\operatorname{Diff}_{\mathrm b}^2\)
smooth in the parameters. Thus \(p\) lies in every weak
graph space. Since \(A(p)=0\) independently of order,
\eqref{eq:weak-splitting} gives \(p\in r^2H_{\mathrm b}^\infty\).
The same identity then gives \(r^2\Delta_{g_0}p\in r^3H_{\mathrm b}^\infty\),
hence smooth dependence in every strong graph norm.
By Theorem~\ref{thm:coefficient-traces} and
Corollary~\ref{cor:smoothing-flatness},
\[
 p=\operatorname{Re}(Bz^{3/2})+R_0,\qquad
 B=B_0+B(h),\qquad R_0\in r^3H_{\mathrm b}^\infty ,
\]
smoothly in families, with \(B\) nowhere zero by smallness at order \(s\).

To recover the higher terms, set \(x=\log r\) and \(I_0=\partial_x^2+\partial_\theta^2\).
As above,
\(r^2\Delta_G-I_0\in r\operatorname{Diff}_{\mathrm b}^2\).
Assume \eqref{eq:intro-expansion} holds through \(j=N\), with coefficients
and remainder \(R_N\in r^{N+3}H_{\mathrm b}^\infty\) smooth in the
parameters. For \(\lambda=N+5/2\), Taylor expansion in \(r^2\Delta_Gp=0\) gives
\[
 I_0R_N=r^\lambda F(y,\theta,x)\pmod{r^{N+4}H_{\mathrm b}^\infty},
 \qquad \deg_x F\le N .
\]
Indeed \((r^2\Delta_G-I_0)R_N\) is in the error space, and lower
powers are excluded by \(I_0R_N\in r^{N+3}H_{\mathrm b}^\infty\)
with measure \(r\dd r\). Solve
\(\big((\partial_x+\lambda)^2-\nu^2\big)W_\nu=F_\nu\)
for a polynomial in \(x\) at each angular frequency. Only \(|\nu|=\lambda\)
can raise the degree by one, and there we take zero constant term.
The other inverses preserve rapid decay in \(\nu\).

To find the free coefficient, set \(U=\chi(R_N-r^\lambda W)\),
where \(\chi\) is supported in the collar and equals one near zero. Then \(I_0U\in r^{N+4}H_{\mathrm b}^\infty\)
smoothly in the parameters. On the full cylinder solve \(I_0V=I_0U\)
at this weight by the bounded Fourier multiplier
\(\big((N+3+i\xi)^2-\nu^2\big)^{-1}\), \(\nu\in\mathbb Z+1/2\),
after conjugation by \(e^{(N+3)x}\).
Since \(r\dd r=e^{2x}\dd x\), the homogeneous difference \(U-V\)
has weights \(e^{(N+2)x}\) at \(-\infty\) and \(e^{(N+3)x}\) at
\(+\infty\). Of the exponentials \(e^{\pm|\nu|x}\), only \(e^{\lambda x}\)
satisfies both conditions. Thus \(U-V=\operatorname{Re}(a z^\lambda)\).
The free coefficient \(a\), recovered continuously on a fixed annulus,
is smooth in the parameters. Since \(R_{N+1}=V\) where \(\chi=1\)
and is smooth elsewhere, the collar stays fixed.

By \eqref{eq:inner-Fermi-map} and Corollary~\ref{cor:smoothing-flatness},
\(\Phi_{g,v}\) agrees to infinite order with the \(g\)-normal exponential
map along \(\Sigma_v\) in the chosen frames, also in families. The expansion and bounds thus
hold in genuine normal coordinates, each parameter derivative costing
at most one \(\mathrm b\)-derivative of the remainder.

We prove Donaldson's deformation theorem as a corollary.

\begin{corollary}[cf.\ {\cite[Theorem~1.1]{Donaldson}}]
Under the assumptions of Theorems~\ref{thm:analytic-main}
and~\ref{thm:regularity},
choose \(\mathcal G\) sufficiently small
and \(\mathcal U,\mathcal K\) accordingly.
Then for every smooth metric \(g\in\mathcal U\) and every
\(\kappa\in\mathcal K\), there is a unique smooth \(v\in\mathcal G\)
such that the transported class \(\kappa\) on \(M\setminus\Sigma_v\)
has a nondegenerate \(\mathbb Z/2\mathbb Z\)-harmonic representative.
\end{corollary}

\begin{proof}
Existence follows from Theorems~\ref{thm:analytic-main}
and~\ref{thm:regularity}. For uniqueness, let a smooth
\(v\in\mathcal G\) satisfy the stated condition. Its harmonic representative
pulls back to \(\omega_0+\alpha_{\kappa-\kappa_0}+dh\), since the
cohomology classes agree.
The expansion in Remark~\ref{rem:related-regularity}, the fact that
\(\Phi_{g,v}\) preserves the normal structure, and Corollary~\ref{cor:smoothing-flatness}
imply \(h\in\ker A\)
by Theorem~\ref{thm:coefficient-traces}.
The pullback is coclosed for \(\Phi_{g,v}^*g\), so \(h\) solves
\eqref{eq:nonlinear-residual}. Since \(v\in\mathcal G\),
\eqref{eq:automatic-smallness} at order \(s\) gives \((v,h)\in\mathcal O\).
Theorem~\ref{thm:analytic-main} now gives \((v,h)=e(g,\kappa)\).
\end{proof}
\appendix
\section{Weighted estimates for the model operator}\label{sec:model-bessel}

In this appendix, we prove the weighted \(L^2\) estimates for
\[
 P=(r\partial_r)^2+\partial_\theta^2-r^2\Lambda^2,
\]
used in the weak and strong graph decompositions in
Section~\ref{sec:preliminaries}. We identify the only angular
frequency that can obstruct each weight gain and prove an estimate
uniform in both the angular and tangential frequencies.

We extend \(P\) and the local system \(\mathcal I\) radially from
the tube to the punctured normal bundle, with \(0<r<\infty\).
The model measure is
\(r\dd r\dd\theta\dd V_\Sigma\), and
\[
 \|v\|_{r^\delta L^2}^2
 =\int_0^\infty r^{1-2\delta}
       \int_\Sigma\int_0^{2\pi}|v(y,r,\theta)|^2
       \dd\theta\dd V_\Sigma\dd r.
\]
We use the Fourier coefficients \(v_\nu\) defined in
\eqref{eq:angular-coefficient}, with \(\Lambda\) acting on
\(N^{-\nu}\) through its induced connection.

\begin{proposition}\label{prop:model-weighted-estimates}
Let \(v\) and \(f\) be \(\mathcal I\)-valued distributions satisfying
\(Pv=f\) for \(0<r<\infty\).
The following estimates hold with a constant \(C\) independent of
\(v\) and \(f\).
\begin{enumerate}[label=\textup{(\roman*)}]
\item If \(v\in rL^2\), \(f\in r^2L^2\), and
\[
 \int_0^\infty r^{-3/2}e^{-r\Lambda}f_{1/2}(r)\dd r=0,
\]
then \(v\in r^2L^2\) and
\[
 \|v\|_{r^2L^2}\leq C\|f\|_{r^2L^2}.
\]
\item If \(v\in r^2L^2\), \(f\in r^3L^2\), and
\[
 \int_0^\infty r^{-5/2}(1+r\Lambda)e^{-r\Lambda}
       f_{3/2}(r)\dd r=0,
\]
then \(v\in r^3L^2\) and
\[
 \|v\|_{r^3L^2}\leq C\|f\|_{r^3L^2}.
\]
\end{enumerate}
\end{proposition}

Both integrals converge absolutely in \(L^2(\Sigma)\) by
Cauchy--Schwarz and \(\Lambda\geq1\).

\begin{proof}
Set \(x=\log r\), \(D=\partial_x\), and take \(\alpha=1\) in \textup{(i)}
and \(\alpha=2\) in \textup{(ii)}. For each \(\nu\in\tfrac12+\mathbb N_0\),
expand the Fourier coefficients \(v_\nu,f_\nu\) in an orthonormal
eigenbasis of
\(\Lambda\) on \(N^{-\nu}\). For each eigenvalue \(\lambda\geq1\),
write \(u,f\) for the corresponding coefficients of \(v,f\). Then
\[
 (D^2-\nu^2-\lambda^2r^2)u=f,\qquad
 r^{1-\alpha}u,\ r^{-\alpha}f\in L^2(\dd x).
\]

We first work at fixed \(\nu,\lambda\). Choose a smooth cutoff \(\eta\)
equal to one near \(-\infty\) and zero near \(+\infty\).
The equation gives \(u\in H^2_{\mathrm{loc}}\), and \(\eta r\) is bounded. Thus
\[
 (D^2-\nu^2)(\eta u)=\eta(f+\lambda^2r^2u)+[D^2,\eta]u
 \in e^{\alpha x}L^2(\dd x).
\]
After conjugation by \(e^{\alpha x}\), the Fourier multiplier
\(\big((\alpha+i\xi)^2-\nu^2\big)^{-1}\) gives a solution
\(V\in e^{\alpha x}H^2(\mathbb R)\) with the same right-hand side,
since \(\alpha\) is an integer and \(\nu\) a half-integer.
The difference \(\eta u-V\) is a linear combination of \(e^{\pm\nu x}\).
It belongs to \(e^{(\alpha-1)x}L^2\) near \(-\infty\) and to
\(e^{\alpha x}L^2\) near \(+\infty\), so only exponents in
\((\alpha-1,\alpha)\) are admissible. Thus \(\eta u-V=c r^\nu\),
with \(c=0\) unless \(\nu=\alpha-\tfrac12\).
In particular, for \(\alpha=2\) the initial weight already excludes
the \(r^{1/2}\) term.

Set
\[
 w=r^{-\alpha}(u-c\eta r^\nu),\qquad
 L=(D+\alpha)^2-\nu^2-\lambda^2r^2 .
\]
Then \(w\in L^2(\dd x)\) by the formula for \(V\) near \(-\infty\)
and the original weight near \(+\infty\). Also \(Lw\in L^2(\dd x)\),
since the correction to \(r^{-\alpha}f\) is \(O(r^{\nu+2-\alpha})\)
as \(r\downarrow0\) and vanishes for large \(r\).

To approximate \(w\) in the graph norm of \(L\), take
\(\eta_R(x)=\eta_0(x/R)\), where \(\eta_0\in\mathcal C_c^\infty(\mathbb R)\)
equals one near zero. Testing \(Lw\) against \(\eta_R^2w\), taking
real parts and absorbing the mixed terms gives, for \(R\geq1\),
\[
 \|\eta_R Dw\|_2^2+\|\lambda r\eta_R w\|_2^2
 \lesssim\|Lw\|_2\|w\|_2+\|w\|_2^2 .
\]
Thus \(Dw\in L^2\) and \([L,\eta_R]w\to0\) in \(L^2\).
Local mollification now gives the desired approximation by
\(\mathcal C_c^\infty(\mathbb R)\).

For \(\nu=\alpha-\tfrac12\), take \(K\) as in
Subsection~\ref{sec:weak-graph}. Since
\(r^\alpha K=r^{1/2}\rho(\lambda r)\in L^2(\dd x)\),
integration by parts and the preceding approximation give
\(\int_{\mathbb R} K r^\alpha Lw\dd x=0\).
The moment condition at this frequency and the boundary identity
for \(\eta r^\nu\) give
\[
 0=\int_{\mathbb R} K f\dd x
   =c\bigl[KD(\eta r^\nu)-(\eta r^\nu)DK\bigr]_{-\infty}^{+\infty}
   =-2\nu c .
\]
Thus \(c=0\) in all cases and \(w=r^{-\alpha}u\).
For \(\alpha=2\) and \(\nu=\tfrac12\), the same approximation gives
\(\int_{\mathbb R}Kf\dd x=0\) automatically, since again
\(r^\alpha K\in L^2(\dd x)\).

It remains to bound \(w\) uniformly. For smooth compactly supported
\(w\), integration by parts gives
\begin{equation}\label{eq:central-modal}
 \|Lw\|_2^2
 =\|(D^2+\alpha^2-\nu^2-\lambda^2r^2)w\|_2^2
  +4\alpha^2\|Dw\|_2^2+4\alpha\|\lambda rw\|_2^2 .
\end{equation}
Taking real parts in \(\langle Lw,w\rangle\) and using
\eqref{eq:central-modal}, we find
\[
 \tfrac34\|w\|_2^2\leq|\alpha^2-\nu^2|\|w\|_2^2
 \leq\|Lw\|_2\|w\|_2+\tfrac14\|Lw\|_2^2 .
\]
By approximation,
\(\|r^{-\alpha}u\|_2\lesssim\|r^{-\alpha}f\|_2\)
uniformly in \(\nu,\lambda\). Summing by Parseval and using
\(r\dd r=e^{2x}\dd x\) proves both assertions.
\end{proof}

\end{document}